\documentclass[11pt,a4paper]{article}
\usepackage[T1]{fontenc}
\usepackage{lmodern,amsmath,amsthm,amssymb}
\usepackage[margin=27mm,top=24mm,bottom=26mm]{geometry}
\usepackage{booktabs,enumitem,microtype,needspace}
\usepackage[hidelinks,bookmarksnumbered=true]{hyperref}
\usepackage{bookmark}
\newcommand{\papertitle}{Clifford--Wolf Subgroups and Quotients of Normal Homogeneous Spaces, I}
\title{Clifford--Wolf Subgroups and Quotients\\[2pt]of Normal Homogeneous Spaces,~I}
\author{Zaili Yan\textsuperscript{1}, Hui Zhang\textsuperscript{2} and Shaoxiang Zhang\textsuperscript{3}}
\newcommand{\affiliations}{%
 \textsuperscript{1}School of Mathematics and Statistics, Ningbo University,\\
 Ningbo, Zhejiang 315211, People's Republic of China\\
 \href{mailto:yanzaili@nbu.edu.cn}{\texttt{yanzaili@nbu.edu.cn}}\\[4pt]
 \textsuperscript{2}School of Mathematics, Southeast University,\\
 Nanjing 211189, People's Republic of China\\
 \href{mailto:huizhang@mail.nankai.edu.cn}{\texttt{huizhang@mail.nankai.edu.cn}}\\[4pt]
 \textsuperscript{3}College of Mathematics and Systems Science,\\
 Shandong University of Science and Technology, Qingdao 266590,\\
 People's Republic of China\\
 \href{mailto:zhangsx@sdust.edu.cn}{\texttt{zhangsx@sdust.edu.cn}}}
\date{}
\hypersetup{pdftitle={\papertitle},pdfauthor={Zaili Yan, Hui Zhang, Shaoxiang Zhang},pdfsubject={Differential geometry},
 pdfkeywords={Clifford-Wolf subgroup, normal homogeneous space, quotient metric, cohomogeneity}}
\setlist[enumerate]{leftmargin=*,label=\textup{(\roman*)},itemsep=2pt,topsep=3pt}
\allowdisplaybreaks[2]
\numberwithin{equation}{section}
\newtheorem{theorem}{Theorem}[section]
\newtheorem{proposition}[theorem]{Proposition}
\newtheorem{lemma}[theorem]{Lemma}
\newtheorem{corollary}[theorem]{Corollary}
\theoremstyle{definition}
\newtheorem*{definition}{Definition}
\newtheorem{remark}[theorem]{Remark}
\newcommand{\R}{\mathbb R}
\newcommand{\C}{\mathbb C}
\newcommand{\Z}{\mathbb Z}
\newcommand{\g}{\mathfrak g}
\newcommand{\m}{\mathfrak m}
\newcommand{\s}{\mathfrak s}
\newcommand{\talg}{\mathfrak t}
\newcommand{\su}{\mathfrak{su}}
\newcommand{\so}{\mathfrak{so}}
\newcommand{\SU}{\mathrm{SU}}
\newcommand{\Sp}{\mathrm{Sp}}
\newcommand{\SO}{\mathrm{SO}}
\newcommand{\Spin}{\mathrm{Spin}}
\newcommand{\ii}{\mathrm{i}}
\newcommand{\Ad}{\operatorname{Ad}}
\newcommand{\ad}{\operatorname{ad}}
\newcommand{\Lie}{\operatorname{Lie}}
\newcommand{\tr}{\operatorname{tr}}
\newcommand{\diag}{\operatorname{diag}}
\newcommand{\Isom}{\operatorname{Isom}}
\newcommand{\rank}{\operatorname{rank}}
\newcommand{\h}{\mathfrak h}
\newcommand{\ff}{\mathfrak f}
\newcommand{\A}{\mathcal A}
\newcommand{\B}{\mathcal B}
\newcommand{\D}{\mathcal D}
\newcommand{\Or}{\mathcal O}
\newcommand{\W}{\mathcal W}
\newcommand{\dist}{\operatorname{dist}}
\newcommand{\dd}{\mathrm d}
\newcommand{\HH}{\mathbb H}
\newcommand{\spalg}{\mathfrak{sp}}
\newcommand{\Fix}{\operatorname{Fix}}
\newcommand{\compacttitle}{Clifford--Wolf subgroups and quotients of normal homogeneous spaces,~I}
\makeatletter
\def\ps@normalpaper{%
 \def\@oddfoot{}\let\@evenfoot\@oddfoot
 \def\@oddhead{\small\itshape\compacttitle\hfil\normalfont\thepage}%
 \let\@evenhead\@oddhead}
\makeatother
\makeatletter
\renewcommand{\maketitle}{%
 \thispagestyle{plain}
 \begin{center}
  {\LARGE\bfseries\linespread{1.08}\selectfont\@title\par}
  \medskip{\large\@author\par}
  \medskip{\small\affiliations\par}
  \ifx\@date\@empty\else\smallskip{\@date\par}\fi
 \end{center}\vspace{.3em}}
\makeatother
\begin{document}
\maketitle

\begin{abstract}
Let $G$ be a compact connected simple Lie group and $H$ a closed
connected subgroup with $0<\dim H<\dim G$. We classify the
Clifford--Wolf subgroups of the identity component of the isometry
group of $M=G/H$ with its normal homogeneous metric. A left translation by $a\in G$
has constant displacement if and only if every conjugate of $a$
commutes with some maximal torus of $H$.
When $M$ is simply connected, we determine which finite subgroups
in the classification yield nonhomogeneous quotients. These occur
only in type $B_n$. Their deck groups act by left translations
and have order two or four. We also determine the connected
isometry groups and orbit spaces of these quotients.
\end{abstract}



\section{Introduction and main theorems}\label{intro}

An isometry $f$ of a connected Riemannian manifold $(M,g)$ is a
\emph{Clifford--Wolf transformation}, or \emph{CW transformation},
if its displacement function
\[
                     \delta_f(x)=d_g(x,f(x))
\]
is constant. Here $d_g$ denotes the Riemannian distance.
When $\delta_f$ is constant, we also use $\delta_f$ for its value.
A subgroup $\Gamma\le\Isom(M,g)$ is a \emph{CW subgroup} if all
its elements are CW transformations. Such a group acts freely,
since a CW transformation with a fixed point is the identity.
A CW subgroup need not be closed.

Suppose that $M$ is simply connected and homogeneous, and let
$\Gamma$ act freely and properly discontinuously by isometries.
We equip $\Gamma\backslash M$ with the quotient metric, so that the
projection is a local isometry \cite[p.~663]{WolfCover}. Wolf proved that
homogeneity of the quotient forces $\Gamma$ to be a CW subgroup
\cite[Th\'eor\`eme~2]{Wolf60}. His converse for Riemannian
symmetric spaces \cite[Theorem~6.1, p.~99]{Wolf62} applies in
particular to round spheres and to the spaces $\SU(2m)/\Sp(m)$
of type AII. In general, however, the converse fails.
Xu and Deng \cite{XD} gave a counterexample on $\Sp(2)$ with
a left-invariant metric. Yan and Zhang \cite{YZ} constructed
counterexamples on oriented real flag manifolds with normal
homogeneous metrics. Nguyen \cite{Nguyen} obtained infinite families
of counterexamples using left-invariant metrics on $\Sp(n)$ and
$\SU(2k)$ for $n,k\ge2$.

We consider a compact connected simple Lie group $G$ and a
closed connected subgroup $H$ with $0<\dim H<\dim G$.
Fix an $\Ad(G)$-invariant inner product $Q$ on $\g=\Lie G$
and let $g$ be the normal homogeneous metric on $M=G/H$ induced
by $Q$. A compact connected Lie group $G$ is called simple here if its
Lie algebra $\g$ is simple. Thus $G$ may have nontrivial centre
and need not be simply connected. We keep these hypotheses
on $G$ and $H$ unless otherwise stated. With $\h=\Lie H$, put
\[
 M=G/H,\qquad o=eH,\qquad
 \m=\h^{\perp_Q},\qquad \g=\h\oplus\m .
\]
The differential of $\pi:G\to G/H$ at the identity $e$ identifies
$\m$ with $T_oM$. Transporting $Q|_\m$ to $T_oM$ and extending
by left translations gives the \emph{normal homogeneous metric}
$g$ induced by $Q$. Equivalently, $\pi:(G,Q)\to(M,g)$ is a
Riemannian submersion. Since $\g$ is simple, $Q$ is a positive
multiple of the negative Killing form. The choice of multiple
affects only the scale of the metric.

For a Lie group $J$ we denote its identity component, Lie algebra
and centre by $J^0$, $\Lie J$ and $Z(J)$, respectively. We write
$C_J(A)$ and $N_J(A)$ for the centralizer and normalizer of a
subgroup $A\le J$. If $a$ lies in a group containing $J$,
then $C_J(a)=\{x\in J:xa=ax\}$.
A subscript $\C$ denotes complexification. We use $\Z_j=\Z/j\Z$
for the cyclic group of order $j$.

Let $I=\Isom(M,g)$. The left and right actions on $M$ are
\[
 L_a(xH)=axH,\qquad R_b(xH)=xb^{-1}H
           \qquad(a\in G,\ b\in N_G(H)).
\]
Right multiplication by $b^{-1}$ preserves the bi-invariant
metric on $G$ induced by $Q$ and maps fibres of $\pi$ to fibres,
so $R_b$ is an isometry. The use of $b^{-1}$ makes $R$ a
homomorphism. The two actions commute, and $\ker R=H$.
Since $\Lie(\ker L)$ is an ideal of $\g$ contained
in $\h$, it vanishes. Thus $\ker L$ is a finite normal subgroup
of the connected group $G$ and is central. Conversely, every
element of $Z(G)\cap H$ acts trivially. Hence $\ker L=Z(G)\cap H$.
We shall use the groups
\begin{equation}\label{actions}
 \B=C_I(L(G))^0,\qquad
 \A=L(G)\B,\qquad
 \D=L(Z(G))\B .
\end{equation}
These products are taken inside $I$, where the factors can
intersect. The centralizer of $L(G)$ is a natural source of
CW transformations. For $f\in C_I(L(G))$ and $a\in G$,
\[
        d_g(L_a o,f(L_a o))=d_g(L_a o,L_a f(o))=d_g(o,f(o)).
\]
We call an isometry \emph{noncentral} if it fails to commute
with some left translation in $L(G)$. This convention depends
on the chosen transitive group. In particular, $L_a$ is noncentral precisely when
$a\notin Z(G)$. To see this, suppose that $L_a$ commutes with
$L(G)$. The map $x\mapsto axa^{-1}x^{-1}$ then takes values
in the finite group $\ker L$ and is constant by connectedness.
Its value at $e$ is $e$.

\medskip
\noindent\emph{The exceptional representations.}
In type $B_n$ the classification depends on how the vector
representation $\rho$ of $G$ restricts to $H$. We first fix
notation for this representation and its invariant subspaces.
For a real inner product space $W$, let $\mathbb S(W)$
be its unit sphere and $\mathbb P_\R(W)$ its space of lines.
We write $\mathbb S^j=\mathbb S(\R^{j+1})$ and use $I_W$
for the identity on $W$ and $I_m$ for the identity matrix of
order $m$. We write $\Fix(A)=\ker(A-I_W)$ for the fixed
subspace of a linear map $A:W\to W$ and $W^J$ for the fixed
subspace of a group $J$ acting linearly on $W$.
A superscript $t$ denotes the transpose of a real matrix. We set $\SO(W)=\{1\}$ if
$\dim W\le1$.

Suppose that $\g$ has type $B_n$, $n\ge2$, including $B_2=C_2$.
Let $V$ be a Euclidean space of dimension $N=2n+1$. We identify
the adjoint group $G/Z(G)$ with $\SO(V)$. The \emph{vector
representation} of $G$ on $V$ is given by the quotient map
\[
                \rho:G\longrightarrow G/Z(G)\simeq\SO(V).
\]
Thus $x\in G$ acts on $V$ by $v\mapsto\rho(x)v$. The map $\rho$
is the identity when $G=\SO(V)$ and the double covering when
$G=\Spin(V)$. Since $\ker L=Z(G)\cap H\le\ker\rho$,
there is a well-defined surjective homomorphism
\[
      \bar\rho:L(G)\longrightarrow\SO(V),\qquad
      \bar\rho(L_x)=\rho(x).
\]
For $v\in\mathbb S(V)$ put
\begin{equation}\label{sigmadef}
 r_v=I_V-2vv^t,\qquad \sigma_v=-r_v,\qquad
 P_v=L\big(\rho^{-1}(\{I_V,\sigma_v\})\big).
\end{equation}
Here $vv^t$ is the orthogonal projection onto $\R v$.
Thus $r_v$ is the reflection in $v^\perp$, and $\sigma_v$
fixes $v$ and acts as minus the identity on $v^\perp$. We call $\sigma_v$
a \emph{negative reflection}. It belongs to $\SO(V)$, and
$P_v=\bar\rho^{-1}(\langle\sigma_v\rangle)$.
Both $\sigma_v$ and $P_v$ depend only on the line $\R v$.

Fix a maximal torus $S$ of $H$. Two fixed subspaces of the
restricted representation $V|_H$ enter the classification. Write
\begin{equation}\label{fixedspaces}
 E=V^H,\qquad U=E^\perp,\qquad
 t=\dim E,\qquad d=\dim U^S,\qquad V^S=E\oplus U^S .
\end{equation}
Thus $t$ is the multiplicity of the trivial $H$-module and
$t+d$ is the dimension of the zero-weight space for $S$.
We recall the two types of nontrivial irreducible summands
that occur in the exceptional case.

\begin{definition}[Little adjoint module, cf.~{\cite[p.~803]{Little}}]
Let $\mathfrak l$ be a compact simple real Lie algebra and let
$W$ be an irreducible real $\mathfrak l$-module. Fix a maximal
toral subalgebra of $\mathfrak l$ and a system of positive roots.
Suppose that the roots have two lengths and let $\theta_s$ denote
the highest short root, that is, the unique dominant short root.
The action of $\mathfrak l$ on $W$ extends to the complexification
$W_\C=W\otimes_\R\C$ by $X(w\otimes z)=(Xw)\otimes z$.
We call $W$ a \emph{little adjoint module} if $W_\C$ is
irreducible as a complex $\mathfrak l$-module and has highest
weight $\theta_s$.
\end{definition}

Thus $W$ is an $\mathfrak l$-invariant real form of Panyushev's
complex little adjoint module $V_{\theta_s}$. Such a real form
exists because $\mathfrak l$ is compact and $V_{\theta_s}$ is
orthogonal \cite[Proposition~2.2(iii)]{Little}. The nonzero
weights of $W_\C$ are precisely the short roots, each with
multiplicity one, and the multiplicity of zero is the number
of short simple roots \cite[Proposition~2.2 and its proof]{Little}.
For the real adjoint module, the highest weight after complexification
is the highest root $\theta$. All roots occur as weights, and zero
has multiplicity $\rank\mathfrak l$. For simply laced root systems
we use only the term \emph{adjoint}.

For each real summand $V_i$ in \eqref{exception} below, taking
$S$-fixed vectors commutes with complexification. Thus
$((V_i)_\C)^S=(V_i^S)_\C$, so the zero-weight multiplicity of
$(V_i)_\C$ equals $\dim_\R V_i^S$.

\par\medskip\noindent
We call a pair $(G,H)$ \emph{exceptional} if it satisfies the
following condition.
\begin{equation*}\tag{E}\label{exception}
\left\{
\begin{aligned}
 &\g\simeq\so(2n+1),\quad n\ge2,\qquad \dim V^S=t+d\ge3.\\
 &\h=\h_1\oplus\cdots\oplus\h_\ell
      \text{ is semisimple with simple ideals }\h_i.\\
 &V|_H=E\oplus V_1\oplus\cdots\oplus V_\ell
      \text{ is an orthogonal sum of }H\text{-modules,}\\
 &\text{where } E=V^H \text{ and each } V_i \text{ is irreducible.}\\
 &\text{Each }\h_i\text{ acts on } V_i
      \text{ by its real adjoint or little adjoint representation}\\
 &\text{and acts trivially on }V_j\text{ for }j\ne i.
\end{aligned}
\right.
\end{equation*}
Each $V_i$ contributes at least one dimension to $U^S$, so $d>0$.
Since $(V^S)^\perp$ is a sum of rotation planes, $t+d$ is odd.
Table~\ref{modules} gives the zero-weight multiplicities.
Section~\ref{modulesec} explains how the multiplicities in $V|_H$
can differ from those in the isotropy representation on $T_oM$.

\newpage
\noindent\emph{The classification.}
We say that $M$ is \emph{locally round} if it has constant
positive sectional curvature. We describe round spaces up to
scale. In the theorem, the standard embedding of $\Sp(m)$ in
$\SU(2m)$ is the one given by its action on $\HH^m\simeq\C^{2m}$.

\begin{theorem}\label{main}
Let $G$ be a compact connected simple Lie group, $H$ a closed
connected subgroup with $0<\dim H<\dim G$, and $Q$ an
$\Ad(G)$-invariant inner product on $\g$. Let $g$ be the
normal homogeneous metric on $M=G/H$ induced by $Q$ and put
$I=\Isom(M,g)$. The following list gives all CW subgroups of $I^0$.
\begin{enumerate}
\item If $M$ is locally round, it is a sphere $\mathbb S(W)$
or a real projective space $\mathbb P_\R(W)$. In the projective
case $\dim W$ is even. In both cases $I^0$ is the image of $\SO(W)$.
For each orthogonal identification $W=\mathbb F^k$, where
$\mathbb F$ is $\R$, $\C$ or the quaternion algebra $\HH$, let
$D_{\mathbb F}$ be the group induced by left multiplication
by unit scalars in $\mathbb F$. A subgroup of $I^0$ is CW if
and only if it lies in $D_{\mathbb F}\cap I^0$ for some such
identification.
\item Suppose that $(\g,\h)=(\su(2m),\spalg(m))$ in the
standard embedding, with $m\ge3$ \textup{(type AII)}. Then $M$
is a central quotient of $\SU(2m)/\Sp(m)$ and $I^0=L(G)$.
A subgroup of $I^0$ is CW if and only if it lies in the image
of some circle $T_\ell$ under the natural action of $\SU(2m)$
on $M$. Here $\ell$ is a complex line in $\C^{2m}$.
Writing $\Pi_\ell$ for the Hermitian orthogonal projection onto
$\ell$, we have
\begin{equation}\label{axial}
 T_\ell=\{z(I_{2m}+(z^{-2m}-1)\Pi_\ell):z\in\C,\ |z|=1\}
           \le\SU(2m).
\end{equation}
\item In all other cases $I^0=\A$ and $C_{I^0}(L(G))=\D$.
Every subgroup of $\D$ is CW. A subgroup of $I^0$ that is
not contained in $\D$ is CW if and only if \eqref{exception}
holds and the subgroup lies in $P_v$ for some $v\in\mathbb S(V)$.
Each such $P_v$ has order two or four, and its noncentral elements
are precisely the $L_a$ with $\rho(a)=\sigma_v$.
\end{enumerate}
Every CW transformation in $I^0$ lies in a CW subgroup on
this list. In particular, all its powers are CW.
\end{theorem}

\medskip
\noindent\emph{Nonhomogeneous quotients by CW subgroups.}
For the quotient problem we assume in addition that $M$ is simply connected.
Since $H$ is connected, the homotopy exact sequence of
$H\to G\to M$ gives
\begin{equation}\label{pi1}
 \pi_1(M,o)\simeq
 \pi_1(G,e)\big/\iota_*\pi_1(H,e),
\end{equation}
where $\iota:H\hookrightarrow G$ is the inclusion. Thus $M$
is simply connected if and only if $\iota_*$ is surjective.
In particular, simple connectivity of $G$ suffices.
For any closed subgroup $H$ of a connected Lie group $G$, simple
connectivity of $G/H$ forces $H$ to be connected, since the
connected covering $G/H^0\to G/H$ must have degree one.

If $\Gamma$ acts freely and properly discontinuously on $M$
by isometries, then $\Gamma\simeq\pi_1(\Gamma\backslash M)$.
Compactness of $M$ forces $\Gamma$ to be finite. Conversely,
every finite CW subgroup acts freely and properly discontinuously.

For $X=\Gamma\backslash M$, write $\operatorname{cohom}(X)$
for the codimension of a principal orbit of $\Isom(X)^0$,
equivalently the dimension of $\Isom(X)^0\backslash X$.
In type $B_n$, the Weyl group $\W_H=N_H(S)/S$ acts on $U^S$
by $(hS)u=\rho(h)u$. We do not assume that this action is faithful.

\newpage
\begin{theorem}\label{hom}
Let $G,H,M,g$ and $I$ be as in Theorem~\ref{main}, and suppose
that $M$ is simply connected. Let $\Gamma\le I^0$ act freely
and properly discontinuously on $M$, and equip
$X=\Gamma\backslash M$ with the quotient metric.
Then the following conditions are equivalent.
\begin{enumerate}
\item $\Gamma$ is a CW subgroup and $X$ is nonhomogeneous.
\item \eqref{exception} holds and there exist $v\in\mathbb S(V)$ and $a\in G$ such that
\begin{equation}\label{failure}
       \rho(a)=\sigma_v,\qquad L_a\in\Gamma\le P_v .
\end{equation}
\end{enumerate}
When these conditions hold, $\pi_1(X)\simeq\Gamma$, $\chi(X)=0$, and
\begin{align}
 \Isom(X)^0&\simeq\big(L(C_G(a)^0)\B\big)/\Gamma ,
       \label{quotgroup}\\
 \Isom(X)^0\backslash X
&\simeq \big(\SO(E)\times\W_H\big)\backslash\mathbb S(E\oplus U^S),
       \label{quotball}\\
 \operatorname{cohom}(X)&=
 \begin{cases}
 d-1,&t=0,\\
 d,&t\ge1 .
 \end{cases}\label{cohom}
\end{align}
Here $\chi$ denotes the Euler characteristic. The identification
in \eqref{quotball} is a homeomorphism, with $\SO(E)$ acting
on $E$ and $\W_H$ on $U^S$.
\end{theorem}

\medskip
\noindent\emph{Organization of the paper.}
Section~\ref{pair} establishes a maximal torus criterion for CW
left translations. Section~\ref{quotients} proves Theorem~\ref{main}
and extends the classification to the full isometry group for
locally round spaces, spaces of type AII and pairs satisfying
\eqref{exception}. In Section~\ref{finite} we prove
Theorem~\ref{hom} by determining the identity component of the
isometry group of the quotient and its orbit space. In
Section~\ref{sec:lifts} we determine the fundamental group of
$P_v\backslash M$, compute the displacement of a negative reflection
and its lifts, and give a criterion for the flag involutions of
Yan and Zhang to lie in $I^0$.

\section{A maximal torus criterion for CW left translations}\label{pair}
Given an element $a\in G$, when does the left translation $L_a$
have constant displacement on $G/H$? Under an additional
hypothesis on the Weyl group of $G$, C\'ampoli
\cite[p.~46]{Campoli83} obtained a necessary condition for $L_a$
to be a CW transformation. He also studied this problem on
real Stiefel manifolds \cite{Campoli86}. For normal homogeneous
metrics, Proposition~\ref{factor} gives a necessary and sufficient
condition in terms of the maximal tori of $H$, without this
additional hypothesis on the Weyl group.

Xu and Wolf \cite[Theorem~1.1]{XW} studied the corresponding
infinitesimal problem. They proved that, under the hypotheses
of Theorem~\ref{main}, the existence of a nonzero Killing field
of constant length induced by $\g$ forces the universal Riemannian
cover of $M$ to be a round odd-dimensional sphere or the symmetric
space $\SU(2m)/\Sp(m)$. A CW left translation of finite order,
however, need not be the time-one map of such a field. The
noncentral elements of $P_v$ in the exceptional case
\eqref{exception} of Theorem~\ref{main}\textup{(iii)} provide
examples.

\subsection{Closest pairs and the factorization of the group}
We first describe the universal cover of $G/H$ and the
isometries that commute with the left action of $G$.

Let $\eta:\widehat G\to G$ be the universal covering homomorphism,
$K=\ker\eta$ and $\widehat H=(\eta^{-1}(H))^0$. The full
inverse image $\eta^{-1}(H)$ need not be connected. Since $H$
is connected, every path in $H$ starting at $e$ lifts from the
identity to a path in $\widehat H$. Thus $\eta(\widehat H)=H$
and $\eta^{-1}(H)=\widehat H K$. With the normal metric induced
by $\eta^*Q$, the space $\widehat G/\widehat H$ is the universal
Riemannian cover of $M$. The covering map and the fundamental
group are given by
\begin{equation}\label{deckcover}
 \widehat G/\widehat H\longrightarrow M,\quad
 x\widehat H\longmapsto\eta(x)H,\qquad
 \pi_1(M)\simeq K/(K\cap\widehat H).
\end{equation}
Indeed, $\widehat G/\widehat H$ is simply connected by
\eqref{pi1}. The central subgroup $K$ acts transitively on
each fibre by left translations, with kernel $K\cap\widehat H$.

Write $d_Q$ for the bi-invariant distance on $G$. We use
$\Ad(x)$ for the differential of conjugation by $x$ and
$\ad X$ for the map $Y\mapsto[X,Y]$. For an $\Ad(H)$-invariant
subspace $W\subseteq\g$, put
\[
 W^H=\{X\in W:\Ad(h)X=X\text{ for all }h\in H\}.
\]
Since $H$ is connected, $W^H=\{X\in W:[X,\h]=0\}$. In particular
$\m^H$ consists of the tangent vectors at $o$ fixed by the
isotropy representation. In \eqref{fixedspaces} the notation
$V^H$ refers to the action of $H$ via $\rho$.

A diffeomorphism commuting with $L(G)$ is determined by its
value at $o$. If this value is $b^{-1}H$, it is fixed by $H$,
so $bHb^{-1}\subseteq H$. The two groups are connected and have
the same dimension, hence they coincide. Thus the diffeomorphism
is $R_b$ for some $b\in N_G(H)$, and every such $R_b$ is an
isometry. At the Lie algebra level we have
\[
 \Lie N_G(H)=\h\oplus\m^H,\qquad
 \Lie C_G(H)=\mathfrak z(\h)\oplus\m^H ,
\]
where $\mathfrak z(\h)$ denotes the centre of $\h$. Indeed,
$H$ is connected and $[\h,\m]\subseteq\m$, so a vector of $\m$
normalizing $\h$ must centralize it. Since $\ker R=H$,
the two Lie algebras have the same image under $\dd R$.
Moreover, $\m^H$ is a Lie subalgebra. For $X,Y\in\m^H$, the
bracket $[X,Y]$ is fixed by $H$ and satisfies
$Q([X,Y],A)=Q(X,[Y,A])=0$ for every $A\in\h$.
Thus $\dd R$ restricts to a Lie algebra isomorphism from
$\m^H$ onto its image. We obtain
\begin{equation}\label{B}
 \begin{gathered}
 C_I(L(G))=R(N_G(H))\simeq N_G(H)/H,\\
 \B=R(C_G(H)^0),\qquad \Lie\B\simeq\m^H .
 \end{gathered}
\end{equation}
Since $\B$ is compact, it contains a circle if and only if
$\m^H\ne0$.

We now compute the displacement of $L_aR_b$, where
$a\in G$ and $b\in N_G(H)$. The Riemannian submersion $\pi$
gives the distance formula \cite[Chapter~7]{Besse}
\[
 d_g(xH,yH)=\min_{h\in H}d_Q(x,yh)\qquad(x,y\in G).
\]
Indeed, projection does not increase length. Conversely, a
minimizing geodesic from $xH$ to $yH$ lifts horizontally from
$x$ to a point of $yH$ without changing length. Taking
$y=axb^{-1}$ and using bi-invariance and $bH=Hb$, we obtain
\begin{equation}\label{disp}
 \delta_{L_aR_b}(xH)=\min_{h\in H}d_Q(x^{-1}ax,bh).
\end{equation}
Let $\Or_a=\{x^{-1}ax:x\in G\}$ be the conjugacy class of $a$.
Call $(u,y)\in\Or_a\times bH$ a \emph{closest pair} if
$d_Q(u,y)=\dist_Q(\Or_a,bH)$. Such pairs exist by compactness.
By \eqref{disp}, $L_aR_b$ is CW if and only if every $u\in\Or_a$
occurs in a closest pair. This observation and the next lemma
hold for any compact connected Lie group with a bi-invariant
metric.

\begin{lemma}[Centralizers at a closest pair]\label{closest}
Let $(u,y)\in\Or_a\times bH$ be a closest pair and write a
minimizing geodesic from $y$ to $u$ as
$\gamma(t)=y\exp(tX)$, $0\le t\le1$. Then
\begin{equation}\label{normalpair}
 X\perp\h,\qquad \Ad(y)X=X,\qquad
              [X,\h\cap\Lie C_G(y)]=0 .
\end{equation}
In particular $u$ commutes with $y$ and with every connected
subgroup of $H$ centralizing $y$.
\end{lemma}
\begin{proof}
We vary the two endpoints independently. Given $T\in\h$ and
$Z\in\g$, consider the smooth variation
\[
 \gamma_s(t)=\exp(stZ)\,\gamma(t)\,
              \exp\bigl(s(1-t)T\bigr)\exp(-stZ),
 \qquad 0\le t\le1 .
\]
Here $\gamma_0=\gamma$, and for every $s$ the endpoints satisfy
\[
 \gamma_s(0)=y\exp(sT)\in bH,\qquad
 \gamma_s(1)=\exp(sZ)u\exp(-sZ)\in\Or_a .
\]
Write $\ell_Q(c)$ for the length of a curve $c$ on $[0,1]$ and
$\mathcal E(c)=\tfrac12\int_0^1\|\dot c(t)\|_Q^2\,\dd t$
for its energy. By the Cauchy--Schwarz inequality and the choice
of the closest pair,
\[
 \mathcal E(\gamma_s)\ge\tfrac12\ell_Q(\gamma_s)^2
 \ge\tfrac12 d_Q\bigl(\gamma_s(0),\gamma_s(1)\bigr)^2
 \ge\tfrac12 d_Q(y,u)^2=\mathcal E(\gamma).
\]
The last equality holds because $\gamma$ is a constant-speed
minimizing geodesic. The curves $\gamma_s$ for $s\ne0$ need
not be geodesics.

Let $W(t)=\left.\partial_s\gamma_s(t)\right|_{s=0}$ be the
variation field. In left trivialization, $\dot\gamma(t)$ is
represented by $X$, and the endpoint values of $W$ are
\[
 y^{-1}W(0)=T,\qquad
 u^{-1}W(1)=\Ad(u^{-1})Z-Z ,
\]
where left multiplication on a tangent vector denotes the
differential of left translation. Since $\gamma$ is a geodesic,
we have $\nabla_{\dot\gamma}\dot\gamma=0$. The first variation
formula for energy gives
\[
 \begin{aligned}
 0&=\left.\frac{\dd}{\dd s}\right|_{s=0}\mathcal E(\gamma_s)\\
  &=\bigl[\langle W,\dot\gamma\rangle_Q\bigr]_{0}^{1}
     -\int_0^1\langle W,\nabla_{\dot\gamma}\dot\gamma\rangle_Q\,\dd t\\
  &=Q\bigl(X,\Ad(u^{-1})Z-Z\bigr)-Q(X,T)\\
  &=Q\bigl(\Ad(u)X-X,Z\bigr)-Q(X,T).
 \end{aligned}
\]
Taking $Z=0$ gives $X\perp\h$, and taking $T=0$ gives
$\Ad(u)X=X$. As $u=y\exp X$, we also have $\Ad(y)X=X$.
This argument does not require differentiability of the distance
function and applies even if $u$ is a cut point of $y$.

It remains to prove the bracket identity in \eqref{normalpair}.
Put $\mathfrak l=\Lie C_G(y)$. We have just shown that
$X\in\mathfrak l$. Conjugation by $k\in C_G(y)^0$
fixes $y$ and preserves $\Or_a$. The conjugated arc thus still
minimizes the distance from $bH$ to $\Or_a$, even though $k$
need not normalize $H$. Hence $\Ad(k)X\perp\h$.
Differentiating at the identity gives
\[
            0=Q([Z,X],T)=Q(Z,[X,T])
                  \quad(Z\in\mathfrak l,\ T\in\h).
\]
For $T\in\h\cap\mathfrak l$ the bracket $[X,T]$ lies in
$\mathfrak l$. Taking $Z=[X,T]$ therefore gives $[X,T]=0$.
Thus $\exp X$ centralizes every connected
subgroup of $H$ that centralizes $y$, and so does $u=y\exp X$.
\end{proof}

\begin{lemma}[Separation of left and right translations]\label{separate}
Suppose $G$ is simple, $a\in G$ and $b\in C_G(H)$.
If $a\in Z(G)$, then $L_aR_b$ is CW. If $a\notin Z(G)$, then
$L_aR_b$ is CW if and only if $b\in Z(G)$ and $L_{ab^{-1}}$ is CW.
\end{lemma}
\begin{proof}
Suppose $L_aR_b$ is CW. Given $u\in\Or_a$, choose $h\in H$
so that $(u,y)$ is a closest pair with $y=bh$. Let $S_h$ be
a maximal torus of $H$ containing $h$. Since $b$ centralizes
$H$, the torus $S_h$ centralizes $y$. By Lemma~\ref{closest},
$u$ commutes with $y$ and $S_h$, hence with $b=yh^{-1}$.
Thus $b$ commutes with every conjugate of $a$.
If $a$ is noncentral, its conjugacy class has positive dimension.
The closed normal subgroup it generates has a nonzero ideal
of $\g$ as its Lie algebra and hence equals $G$. It follows that
$b\in Z(G)$ and $L_aR_b=L_{ab^{-1}}$.

Conversely, if $a$ is central then $L_aR_b$ commutes with the
transitive group $L(G)$. If $b$ is central then $L_aR_b$ is
the left translation $L_{ab^{-1}}$, which is CW by hypothesis.
\end{proof}

\medskip
\noindent\emph{The torus criterion.}
For a left translation, the commutation relation in
Lemma~\ref{closest} yields a necessary and sufficient condition.
Fix maximal tori $S$ of $H$ and $T$ of $G$ with
$S\le T$, and put
\[
                  F=C_G(S),\qquad \W_G=N_G(T)/T.
\]
The centralizer $F$ of the torus $S$ is connected
\cite[Corollary~4.51]{Knapp} and has maximal torus $T$.
The centralizer $C_G(a)$ of an element may be disconnected.
The factorization below uses all its components. Conjugating
$a$ preserves the CW property of $L_a$, so we may assume
$a\in T$.

We record an observation about maximal tori that will also
be used to describe the orbit space of a quotient.

\begin{lemma}\label{torusorbits}
Let a compact connected Lie group $H$ act continuously on a
Hausdorff space $Y$, and let $S$ be a maximal torus of $H$.
For each $y\in Y^S$ one has
\[
              (H\cdot y)\cap Y^S=N_H(S)\cdot y .
\]
\end{lemma}
\begin{proof}
If $hy$ is fixed by $S$, then $S$ and $h^{-1}Sh$ are maximal
tori of the identity component of the stabilizer $H_y$. Hence
$kSk^{-1}=h^{-1}Sh$ for some $k\in H_y^0$. Now $hk$ normalizes
$S$ and $hky=hy$. The reverse inclusion follows from the
definition of the normalizer. See also \cite[Lemma~3.1]{Baird}.
\end{proof}

\begin{proposition}[Factorization criterion]\label{factor}
Let $G$ be a compact connected Lie group, $H$ a closed
connected subgroup, and $a\in T$, where $S\le T$ and
$F=C_G(S)$ are as above. For a normal metric on $G/H$ the
following conditions are equivalent.
\begin{enumerate}
\item $L_a$ has constant displacement on $G/H$.
\item Every conjugate of $a$ commutes with some maximal torus of $H$.
\item $\Or_a=H\cdot(F\cdot a)$, where the dots denote conjugation,
so that $F\cdot a=\{faf^{-1}:f\in F\}$.
\item $G=H F C_G(a)$ as a product of subsets.
\end{enumerate}
Thus the CW property of a left translation is independent of the
choice of bi-invariant metric on $G$. If $L_a$ is CW, so is
$L_{a^j}$ for every $j\in\Z$.
\end{proposition}
\begin{proof}
Assume \textup{(i)} and let $u\in\Or_a$. Choose $h\in H$
such that $(u,h)$ is a closest pair. A maximal torus of $H$
containing $h$ centralizes $h$, so it also centralizes $u$ by
Lemma~\ref{closest}. This proves \textup{(ii)}.

By conjugacy of maximal tori in $H$, condition \textup{(ii)}
says that $\Or_a=H\cdot(\Or_a\cap F)$. Each element of
$\Or_a\cap F$ is $F$-conjugate to a point of $T$, hence to
some $a_j\in\W_G a$. We have therefore covered $\Or_a$ by
finitely many compact sets $H\cdot(F\cdot a_j)$.

Two such sets are either disjoint or equal.
If they meet, there are $H$-conjugate points in the two
$F$-orbits. Both points are fixed by $S$ under conjugation.
By Lemma~\ref{torusorbits} an element of $N_H(S)$ conjugates
one to the other.
This element normalizes $F$ and therefore carries the first
$F$-orbit onto the second. Their $H$-saturations coincide.
Since $\Or_a$ is connected, it must equal the set containing
$a$, namely $H\cdot(F\cdot a)$. This proves \textup{(iii)}.
The inverse image of $H\cdot(F\cdot a)$ under
$x\mapsto xax^{-1}$ is $HFC_G(a)$, which proves the equivalence
of \textup{(iii)} and \textup{(iv)}.

Finally, assume \textup{(iii)}. Choose a closest pair $(u,h)$
and conjugate it by an element of $H$ so that $h\in S$.
Lemma~\ref{closest} gives $u\in F$. Put $r=\dist_Q(\Or_a,H)$.
Although $F$ need not normalize $H$, each $f\in F$ centralizes
$h\in S$. Hence
\[
 r\le\dist_Q(fuf^{-1},H)\le d_Q(fuf^{-1},h)=d_Q(u,h)=r .
\]
The distance is also $r$ on $H\cdot(F\cdot u)$ by $H$-invariance.
To see that this is all of $\Or_a$, write $u=h_0vh_0^{-1}$
with $h_0\in H$ and $v\in F\cdot a$ by \textup{(iii)}.
Both $u$ and $v$ are fixed by $S$. Lemma~\ref{torusorbits}
gives $n\in N_H(S)$ with $u=nvn^{-1}$. Since $n$ normalizes
$F$, we have $H\cdot(F\cdot u)=H\cdot(F\cdot a)=\Or_a$.
This proves \textup{(i)}.

Condition \textup{(iv)} makes no reference to the metric and
passes to every power of $a$ since $C_G(a)\le C_G(a^j)$.
\end{proof}

\subsection{Restricting roots to the isotropy torus}\label{rootsection}
We return to the setting of Theorem~\ref{main}. The
factorization in Proposition~\ref{factor} depends on how the
roots of $G$ restrict to $S$. Write
$\s=\Lie S$, $\talg=\Lie T$ and $\ff=\Lie F$. We use real
coordinates for the root systems $\Delta\subseteq\talg^*$ of
$\g_\C$ and $\Delta_H\subseteq\s^*$ of $\h_\C$, relative to
$\talg_\C$ and $\s_\C$, respectively. Thus $\ad X$ acts on the
root line $(\g_\C)_\alpha$ by $\ii\alpha(X)$ for $X\in\talg$,
where $\ii^2=-1$. We use the same symbol for the corresponding
character of $T$, so
$\alpha(\exp X)=\exp(\ii\alpha(X))$ and
$(\alpha+\alpha')(a)=\alpha(a)\alpha'(a)$.
For $w\in\W_G$ we write $wa=nan^{-1}$, where $n$ is any
representative of $w$ in $N_G(T)$. With this convention,
$\alpha(wa)=(w^{-1}\alpha)(a)$.

Set
\[
 \Delta_0=\{\alpha\in\Delta:\alpha|_\s=0\},\qquad
 \ff_\C=\talg_\C\oplus
            \bigoplus_{\alpha\in\Delta_0}(\g_\C)_\alpha .
\]
The second equality describes the zero-weight space of $S$
on $\g_\C$. We use the root system conventions of
\cite{Bourbaki,Knapp}.

\medskip
\noindent\emph{Case 1. No root vanishes on $\s$.}
In this case $F=T$. Since $a\in T$, Proposition~\ref{factor} says that
$L_a$ is CW precisely when $H$ acts transitively on $\Or_a$ by
conjugation. For noncentral $a$, this transitivity forces
$C_G(H)=Z(G)$. Indeed, any $b\in C_G(H)$ lies in a maximal
torus containing some conjugate of $a$. It therefore commutes
with that conjugate and hence with the entire $H$-orbit.
As in Lemma~\ref{separate}, $\Or_a$ generates $G$ as a closed
normal subgroup.

\begin{proposition}\label{regularcase}
Suppose $\Delta_0=\varnothing$ and $L_a$ is CW for some
$a\in T\setminus Z(G)$. Then $M$ is locally round or
$(\g,\h)=(\su(2m),\spalg(m))$ in the standard embedding
with $m\ge3$.
\end{proposition}
\begin{proof}
Transitivity of $H$ on $\Or_a$ gives $G=HC_G(a)$.
The orbit map $H\to\Or_a$ is a submersion. Its differential at
the identity, together with $T\le C_G(a)$, gives
\[
        \g=\h+\mathfrak c,\qquad
        \mathfrak c=\Lie C_G(a),\qquad
        \rank\mathfrak c=\rank\g .
\]
Both subalgebras are proper. If $\rank\h=\rank\g$, then $S=T$
and $a\in H$. The CW left translation $L_a$ would fix $o$, hence
would be the identity, contradicting $a\notin Z(G)$. We thus
have $\rank\h<\rank\g$.

For the Lie algebra decomposition we can use the connected
subgroup $C=C_G(a)^0$, even when $C_G(a)$ is disconnected.
Indeed, $\g=\h+\mathfrak c$ makes the $H$-orbit of $eC$ in
$G/C$ open. It is closed by compactness, so $G=HC$. In
particular, writing $x=hc$ with $h\in H$ and $c\in C$ gives
$\Ad(x)\mathfrak c=\Ad(h)\mathfrak c$ while $\Ad(h)\h=\h$.
Thus, once $\h$ is fixed, the conjugacy class of $\mathfrak c$
determines the pair up to simultaneous conjugation.

We first recall Onishchik's list of decompositions
$\g=\mathfrak k_1+\mathfrak k_2$ of a compact simple Lie algebra
into two proper subalgebras \cite[Theorem~4.1 and Table~7]{Oni}
(see also \cite[Theorem~3.1 and Table~1]{BSTW}). The factors may
be interchanged. Commas in the last column separate the alternatives
for $\mathfrak k_2$, and $\mathfrak q$ stands for $0$, $\mathfrak u(1)$
or $\spalg(1)$.
\begin{equation}\label{onitable}
\begingroup
\setlength{\arraycolsep}{5pt}
\renewcommand{\arraystretch}{1.12}
\begin{array}{@{}l l l l@{}}
 \toprule
 \text{Type} & \g & \mathfrak k_1 & \mathfrak k_2\\
 \midrule
 A_{2m-1}\ (m\ge2)&\su(2m)&\spalg(m)&\su(2m-1),\ \mathfrak u(2m-1)\\
 D_m\ (m\ge4)&\so(2m)&\so(2m-1)&\su(m),\ \mathfrak u(m)\\
 B_3&\so(7)&\mathfrak g_2&\so(6)\\
 B_3&\so(7)&\mathfrak g_2&\so(5),\ \so(5)\oplus\so(2)\\
 D_{2r}\ (r\ge2)&\so(4r)&\so(4r-1)&\spalg(r)\oplus\mathfrak q\\
 D_8&\so(16)&\so(15)&\so(9)\\
 D_4&\so(8)&\so(7)_{\mathrm{spin}}&
     \so(5)\oplus\mathfrak q,\ \so(6),\\
 &&&\so(6)\oplus\so(2),\ \so(7)\\
 \bottomrule
\end{array}
\endgroup
\end{equation}
We now impose the condition $\rank\h<\rank\g=\rank\mathfrak c$.
Exactly one factor must have full rank, and it must be
$\mathfrak c$. Consider first the symplectic family of type
$D_{2r}$ in the fifth row of \eqref{onitable}. Here $\mathfrak q$
acts by right quaternionic multiplication on $\HH^r$. The two
factors have ranks $2r-1$ and $r+\rank\mathfrak q\le r+1$, both
strictly less than $2r$ for $r\ge2$. In the sixth row, of type
$D_8$, the embedding of $\so(9)$ in $\so(16)$ is given by the
real spin representation. The ranks of $\so(15)$ and $\so(9)$
are $7$ and $4$, respectively, both less than $8$. Thus neither
row can occur, even if we interchange the factors.

In the first four rows of \eqref{onitable}, $\mathfrak k_1$ has
rank strictly less than $\rank\g$, so $\h=\mathfrak k_1$. The
only choices of full rank for $\mathfrak c=\mathfrak k_2$ are,
in order, $\mathfrak u(2m-1)$, $\mathfrak u(m)$, $\so(6)$ and
$\so(5)\oplus\so(2)$.

The last row requires a separate argument. Here
$\so(7)_{\mathrm{spin}}$ fixes a unit half-spinor, while the
subalgebras in the last column act by orthogonal blocks on
$\R^8$. Only $\so(6)\oplus\so(2)$, the stabilizer of an oriented
two-plane, has rank four. By triality
this decomposition is equivalent to the second row with $m=4$.
Indeed, the diagram automorphism of $D_4$ interchanging the
corresponding half-spin node and the vector node sends
$\so(7)_{\mathrm{spin}}$ to the stabilizer of a unit vector.
In torus coordinates, the other factor is the centralizer of
$(1,0,0,0)$. The same automorphism sends this vector to a
half-spin weight $\tfrac12(1,1,1,\pm1)$. Twice this weight
represents an orthogonal complex structure on $\R^8$, so its
centralizer in $\so(8)$ is $\mathfrak u(4)$. We apply the
automorphism on $\widehat G$ in \eqref{deckcover}, transporting
$\widehat H$ and $K$ together. It need not descend to a
prescribed quotient of $\Spin(8)$.

It remains to identify the normal metrics in the first four rows.
In the second row the universal cover is the round sphere
$\Spin(2m)/\Spin(2m-1)\simeq\mathbb S^{2m-1}$ up to scale.
The universal cover in the first row with $m=2$ is likewise
round by the low-rank isomorphism $A_3=D_3$, since
$\SU(4)/\Sp(2)\simeq\Spin(6)/\Spin(5)$.
In the third and fourth rows the real spin representation
identifies $\Spin(7)/G_2$ with $\mathbb S^7$. The isotropy
representation is irreducible \cite[Section~6, preceding
Proposition~6.6]{XW}, so the normal metric is round up to scale.
Thus $M$ is locally round in all these cases. The first row
with $m\ge3$ gives the standard embedding
$\spalg(m)\subset\su(2m)$, as in case~\textup{(ii)} of
Theorem~\ref{main}.
\end{proof}

\medskip
\noindent\emph{Case 2. Some root vanishes on $\s$.}
Here $F$ strictly contains $T$, and $H$ need no longer be
transitive on $\Or_a$. Instead, we differentiate the
factorization and examine each nonzero $S$-weight separately.
Several roots of $G$ can have the same nonzero restriction to
$\s$. If $L_a$ is CW, then for each $w\in\W_G$ at most one
of the corresponding root lines can carry a nontrivial action
of $\Ad(wa)$.

For $\beta\in\s^*$, let $\g_\beta$ and $\h_\beta$ denote the
$S$-weight spaces in $\g_\C$ and $\h_\C$, respectively.
We reserve $(\g_\C)_\alpha$ for a root space relative to $T$.
For $\beta\ne0$ we have
\[
 \g_\beta=\bigoplus_{\alpha\in\Delta,\ \alpha|_\s=\beta}
                    (\g_\C)_\alpha,\qquad
 \dim_\C\h_\beta=\mathbf 1_{\Delta_H}(\beta) .
\]
Here the indicator on the right equals one on $\Delta_H$ and
zero elsewhere. Because $\s\ne0$ and the
roots span $\talg^*$, we also have $\Delta_0\ne\Delta$.

\begin{lemma}[A bound on each restricted weight]\label{bound}
Suppose $a\in T\setminus Z(G)$ and $L_a$ is CW. Then for
every $w\in\W_G$ and every nonzero $\beta\in\s^*$,
\begin{equation}\label{rootbound}
 \#\{\alpha\in\Delta:\ \alpha|_\s=\beta,\ \alpha(w a)\ne1\}
 \ \le\
 \begin{cases}
  1,&\beta\in\Delta_H,\\
  0,&\beta\notin\Delta_H .
 \end{cases}
\end{equation}
\end{lemma}
\begin{proof}
Fix $w\in\W_G$. Since $L_{wa}$ is conjugate to $L_a$,
Proposition~\ref{factor} applied to $wa$ shows that the map
\[
             H\times F\longrightarrow \Or_a,\qquad
             (h,f)\longmapsto (hf)(wa)(hf)^{-1}
\]
is onto. By Sard's theorem its differential is surjective at
some $(h_0,f)$. Left translation by $h_0^{-1}$ in the first
factor corresponds to conjugation by $h_0^{-1}$ in the target,
so we may work at $(e,f)$. Put $u=f(wa)f^{-1}$. Differentiating
the conjugation action identifies $T_u\Or_a$ with
$\g/\Lie C_G(u)$. For $Y\in\h$ and $Z\in\ff$, the curve
$s\mapsto(\exp(sY),\exp(sZ)f)$ maps to a curve whose tangent
vector represents the class of $Y+Z$. Surjectivity gives
\begin{equation}\label{sum}
                   \g=\h+\ff+\Lie C_G(u).
\end{equation}
Although $u$ need not equal $wa$, it belongs to $F$ and hence
commutes with $S$. All three summands in \eqref{sum} are
therefore $S$-invariant. After complexification, the summand
$\ff_\C$ contributes only to weight zero. For $\beta\ne0$ we
obtain
\[
  \g_\beta=\h_\beta+
    \ker\big((\Ad(u)-I_{\g_\C})|_{\g_\beta}\big).
\]
The kernel has codimension at most $\dim_\C\h_\beta$ in
$\g_\beta$. Since $f\in C_G(S)$, the restriction of $\Ad(f)$
to $\g_\beta$ conjugates $\Ad(wa)|_{\g_\beta}$ to
$\Ad(u)|_{\g_\beta}$. Their fixed spaces have the same codimension.
On each root line $(\g_\C)_\alpha$ with $\alpha|_\s=\beta$,
$\Ad(wa)$ acts by the scalar $\alpha(wa)$. Thus each line with
$\alpha(wa)\ne1$ contributes exactly one to this codimension,
which proves \eqref{rootbound}.
\end{proof}

\begin{proposition}[The ambient root system]\label{typeB}
Suppose $\Delta_0\ne\varnothing$, $a\in T$ is noncentral and
$L_a$ is CW. Then $\Delta$ has type $B_n$ with $n\ge2$, some
short root vanishes on $\s$, and $\rho(a)=\sigma_v$ for a unit
vector $v$ spanning $V^T$.
\end{proposition}
\begin{proof}
Use the Weyl-invariant inner product on $\talg^*$ and let
$s_\alpha$ be the reflection in the hyperplane perpendicular
to $\alpha$. We write
$\langle\beta,\alpha^\vee\rangle=2(\beta,\alpha)/(\alpha,\alpha)$.
In the simply laced case we call all roots short. The short roots
span $\talg^*$ by Weyl irreducibility and generate the root lattice.
Indeed any long root $\delta$ is nonorthogonal to some short root
$\alpha$. The Cartan integer
$\langle\alpha,\delta^\vee\rangle$ is then $\pm1$, so $\delta$
is, up to sign, the difference of the short roots $\alpha$ and
$s_\delta\alpha$. Since $a$ is noncentral, some short root has
nontrivial value on $a$. All short roots are Weyl conjugate.
Consequently every nonzero restriction $\beta=\alpha|_\s$ of a
short root is an $H$-root by \eqref{rootbound}.

We claim that every $\delta\in\Delta_0$ is perpendicular to
every short root $\alpha\notin\Delta_0$. Suppose first that $\delta$ is
short and nonorthogonal to $\alpha$. The two roots are
nonproportional and have equal length. After changing the sign
of $\delta$ we have $\langle\delta,\alpha^\vee\rangle=-1$.
Thus $s_\alpha\delta=\alpha+\delta$ is short.
Choose $w$ with $\alpha(wa)\ne1$. Since $\alpha+\delta$ and
$\alpha$ restrict to the same nonzero weight, \eqref{rootbound}
gives $(\alpha+\delta)(wa)=1$ and hence $\delta(wa)\ne1$.
But
\[
 \alpha(s_\alpha wa)=\alpha(wa)^{-1}\ne1,\qquad
 (\alpha+\delta)(s_\alpha wa)=\delta(wa)\ne1 ,
\]
contrary to \eqref{rootbound} at $s_\alpha w$.

Suppose next that $\delta$ is long and nonorthogonal to $\alpha$.
Write $\beta=\alpha|_\s$. Since
$|\langle\alpha,\delta^\vee\rangle|=1$, we have
$|\langle\delta,\alpha^\vee\rangle|=k$ and
$(s_\alpha\delta)|_\s=\pm k\beta$
with $k=(\delta,\delta)/(\alpha,\alpha)\in\{2,3\}$.
Since $\beta$ is an $H$-root and $\Delta_H$
is reduced, this multiple is not a root of $H$. It follows from
\eqref{rootbound} that $(s_\alpha\delta)(wa)=1$ for every
$w\in\W_G$. By Weyl conjugacy every long root is trivial on
$\W_G a$.
But $\alpha$ and $s_\delta\alpha$ are distinct short roots with
the same nonzero restriction. Their difference is an integral
multiple of $\delta$, so their values on $wa$ agree. Choosing $w$ with
$\alpha(wa)\ne1$ contradicts \eqref{rootbound} again.

Since the short roots span $\talg^*$ and $\s\ne0$, at least one
short root has nonzero restriction to $\s$. At least one must also vanish on $\s$,
for otherwise every $\delta\in\Delta_0$ would be perpendicular
to all of $\talg^*$. Thus the short roots split into two
nonempty sets, and every root in one is orthogonal to every root
in the other. By the
classification of irreducible reduced root systems
\cite[Chapter~VI]{Bourbaki}, this occurs only for $B_n$, $n\ge2$,
with $B_2=C_2$ written in $B$ coordinates. Indeed the short
subsystems in $C_n$ ($n\ge3$), $F_4$, and $G_2$ are respectively
$D_n$, $D_4$, and $A_2$, all irreducible.

Write the short roots of $B_n$ as $\pm e_i$ and set
$z_i=e_i(a)$. Some $e_j$ vanishes on $\s$, and some $e_i$
has nonzero restriction. The three roots $e_i,e_i+e_j,e_i-e_j$
have that same restriction. Fix $p$ with $z_p\ne1$.
For each $q\ne p$ choose a Weyl permutation placing $z_p$ in
the $i$th position and $z_q$ in the $j$th. Since $e_i$ already
takes a nontrivial value, \eqref{rootbound} forces
$z_pz_q=z_pz_q^{-1}=1$. Thus $z_p=z_q=-1$. Varying $q$ shows
that all coordinates are $-1$. Consequently $\rho(a)$ fixes
the line $V^T$ pointwise and acts as $-I$ on its orthogonal
complement, as required.
\end{proof}

\subsection{The restriction of the vector representation to \texorpdfstring{$H$}{H}}\label{modulesec}

Suppose that $\g$ has type $B_n$ and $\Delta_0\ne\varnothing$.
By Proposition~\ref{typeB}, any noncentral CW left translation
projects to a negative reflection. We now determine precisely
when such a reflection lifts to a CW left translation.

Two representations of $H$ play different roles here. Condition
\eqref{exception} concerns the restriction $\rho|_H$ of the
vector representation of $G$ on $V$, whereas the isotropy
representation acts on $T_oM$
via $h\mapsto\Ad(h)|_\m$. The differential
$\dd\rho:\g\to\so(V)$ intertwines $\Ad|_H$ with conjugation by
$\rho(H)$, giving the $H$-module isomorphisms
\[
 T_oM\simeq\g/\h\simeq
       \so(V)/\dd\rho(\h)\simeq
       \big(\textstyle\bigwedge^2 V\big)/\dd\rho(\h).
\]
In the last expression we use the identification
$x\wedge y\mapsto(z\mapsto\langle y,z\rangle x-
\langle x,z\rangle y)$.

Since $H$ fixes $E$ pointwise, $\dd\rho(\h)$ lies in
$\so(U)\simeq\bigwedge^2 U$. Expanding $\bigwedge^2 V$ with
respect to $V=E\oplus U$ therefore gives
\[
 T_oM\simeq\textstyle\bigwedge^2 E\oplus(E\otimes U)
          \oplus\bigl((\bigwedge^2 U)/\dd\rho(\h)\bigr).
\]
In particular, $E\otimes U\simeq U^{\oplus t}$ as an $H$-module.
Thus the multiplicities in the isotropy representation can
differ from those in $V|_H$, to which \eqref{exception} applies.

Table~\ref{modules} lists the nontrivial summands allowed by
\eqref{exception}. The last four rows describe real forms of the
little adjoint modules listed by Panyushev \cite[Table~1, p.~812]{Little}.
For each of these modules, the multiplicity of the zero weight equals
the number of short simple roots \cite[Proposition~2.2(ii)]{Little}.
The entries for $B_2$ and $C_2$ describe the same five-dimensional module.
For example, in type $B_r$ with $r\ge2$ the
highest root is $e_1+e_2$ and the highest short root is $e_1$.
The vector representation of $\so(2r+1)$ has complex weights
$0,\pm e_1,\ldots,\pm e_r$, each once. It is the little adjoint
module and contributes one dimension to $U^S$, whereas the
adjoint module contributes $r$. For a given decomposition,
summing the last column over the nontrivial summands gives
$d=\dim U^S$. The distinction between the two sets of weights
also enters the lifting criterion in Theorem~\ref{thm:spinlift}.

\begin{table}[!htbp]
\centering\small
\caption{Nontrivial irreducible summands of $V|_H$ under
\eqref{exception}.}\label{modules}
\setlength{\tabcolsep}{4pt}\renewcommand{\arraystretch}{1.22}
\begin{tabular*}{\linewidth}{@{\extracolsep{\fill}}llll@{}}
\toprule
Type of $\h_i$ & Module $V_i$ & $\dim V_i$ & $\dim V_i^S$\\
\midrule
Any & adjoint & $\dim\h_i$ & $\rank\h_i$\\
$B_r$, $r\ge2$ & vector representation & $2r+1$ & $1$\\
$C_r$, $r\ge2$ & traceless quaternionic Hermitian matrices
 & $r(2r-1)-1$ & $r-1$\\
$G_2$ & little adjoint & $7$ & $1$\\
$F_4$ & little adjoint & $26$ & $2$\\
\bottomrule
\end{tabular*}
\end{table}

\begin{lemma}\label{weightlemma}
Suppose $\g$ has type $B_n$, $\Delta_0\ne\varnothing$ and
$L_a$ is CW for some $a\in T\setminus Z(G)$. Then every
nonzero $S$-weight of $V_\C$ is a root of $H$ and occurs with
multiplicity one. In particular, $(G,H)$ satisfies \eqref{exception}.
This condition alone implies
\begin{equation}\label{centralrep}
 C_{\SO(V)}(\rho(H))^0=\SO(E),\qquad \Lie\B\simeq\so(E),
\end{equation}
where $\SO(E)$ acts trivially on $U$.
\end{lemma}
\begin{proof}
By Proposition~\ref{typeB}, $\rho(a)=\sigma_v$ for a unit vector
$v$ spanning $V^T$. Put $W=v^\perp$. We use the identification
$\g\simeq\bigwedge^2 V$ at the start of this subsection, before
passing to the quotient by $\dd\rho(\h)$. Since $\sigma_v$ fixes
$v$ and acts as $-I$ on $W$, $\Ad(a)$ acts as $-I$ on $v\wedge W$
and as $I$ on $\bigwedge^2 W$. Thus $x\mapsto v\wedge x$ maps
$W$ isomorphically onto the $(-1)$-eigenspace of $\Ad(a)$.
This map is $S$-equivariant because $S$ fixes $v$.

Passing from $V$ to $W$ removes just one fixed line. Indeed,
$V^S=\R v\oplus W^S$, and all nonzero $S$-weight spaces are
unchanged. The complexified $(-1)$-eigenspace is the sum of
the root lines with $\alpha(a)\ne1$. Hence for every nonzero
$S$-weight $\beta$ of $V_\C$, Lemma~\ref{bound} with $w=1$ gives
\[
 1\le\dim_\C (V_\C)_\beta
 =\#\{\alpha\in\Delta:\alpha|_\s=\beta,\ \alpha(a)\ne1\}
 \le\dim_\C\h_\beta\le1.
\]
Thus $\beta$ is a root of $H$ and has multiplicity one in $V_\C$.

The roots of $H$ vanish on the centre of $\h$, which lies
in $\s$. Thus the centre acts trivially on $V$. Since $\dd\rho$
is injective, this centre is zero and $\h$ is semisimple.
The highest weight of each nontrivial irreducible summand of
$V_\C$ is a root of a single simple ideal. Its restriction to every
other ideal is zero, so those ideals act trivially on the summand.
The only dominant roots of the acting ideal are the highest root
and, in the case of two root lengths, the highest short root.
Hence the summand is adjoint or little adjoint. Two
summands supported on the same ideal would both contain its
short roots, contrary to multiplicity one. Every ideal occurs
because $\dd\rho$ is injective.

Each such module is self-dual, since its highest weight and
the negative of that weight are Weyl conjugate. For compact
$H$ the conjugate module is isomorphic to the dual. Each
nontrivial summand occurs only once, so complex conjugation
with respect to $V$ preserves it.
Their real forms are absolutely irreducible and pairwise
inequivalent as $H$-modules, hence mutually orthogonal by Schur's lemma.

Finally, the zero $T$-weight of $V_\C$ has multiplicity one.
Each pair $\pm e_j$ vanishing on $\s$ contributes two further
dimensions to $V^S$. Thus the restriction to $H$ of the vector
representation of $G$ in type $B_n$ satisfies
\begin{equation}\label{fixedcount}
  t+d=\dim V^S=1+2\#\{j:e_j|_\s=0\}.
\end{equation}
In the present case Proposition~\ref{typeB} supplies at least
one such pair, so $t+d\ge3$. This proves \eqref{exception}.
Conversely, \eqref{fixedcount} shows that whenever $t+d\ge3$,
a short root vanishes on $\s$.

Now assume only \eqref{exception}. Since the $V_i$ are absolutely
irreducible and pairwise inequivalent, Schur's lemma implies that
each element of $C_{\SO(V)}(\rho(H))$ acts by a sign on each $V_i$.
The identity component thus fixes $U$ pointwise. Conversely, every
element of $\SO(E)$ extended by the identity on $U$ commutes with
$\rho(H)$. This proves the first equality in \eqref{centralrep}.
The covering $\rho$ identifies the centralizer Lie algebras,
and $\Lie C_G(H)\cap\h$ is the centre of $\h$, which is zero.
Thus \eqref{B} gives $\Lie\B\simeq\so(E)$. In particular,
$\dim\B>0$ precisely when $t\ge2$. The global form of $\B$
can still depend on the covering kernel.
\end{proof}

To prove sufficiency, we show that every orbit meets the
zero-weight space. For $w\in V$, write
$\h w=\{\dd\rho(X)w:X\in\h\}$ for the tangent space to $H\cdot w$
at $w$. We use $A\ominus B=A\cap B^\perp$ for $B\subseteq A$.

\begin{lemma}[A section for the action of $H$ on $V$]\label{section}
Under \eqref{exception}, every $H$-orbit in $U$ meets $U^S$
and $H\cdot V^S=V$. For $w\in U^S$ we have
$\h w\subseteq U\ominus U^S$, with equality on a dense open
subset of $U^S$.
\end{lemma}
\begin{proof}
Write $U_\beta$ for the $\beta$-weight space of $U_\C$.
By the weight description in Section~\ref{intro}, each
nonzero weight $\beta$ is a root of $H$ and $\dim_\C U_\beta=1$.
For $w\in U^S$ the Cartan subalgebra $\s_\C$ kills $w$, and a
root vector of weight $\beta$ sends $w$ into $U_\beta$. Thus
$\h w\perp U^S$.

Fix a nonzero weight $\beta$ and choose an
$\mathfrak{sl}_2$-triple $(e_\beta,f_\beta,h_\beta)$ for this
root, with $[e_\beta,f_\beta]=h_\beta$. For $0\ne u\in U_\beta$
we have $e_\beta u=0$, since $2\beta$ is not a weight. Hence
\[
 f_\beta u\in (U^S)_\C,\qquad
 e_\beta f_\beta u=h_\beta u=2u .
\]
Since $U^S$ spans $(U^S)_\C$ over $\C$, the restriction of
$e_\beta$ to $U^S$ cannot vanish identically. Its kernel in
$U^S$ is therefore a proper real subspace. Outside the union of these finitely many
kernels, each $e_\beta w$ spans $U_\beta$. Thus
$(\h w)_\C=\h_\C w$ contains every nonzero weight space.
Together with $\h w\perp U^S$, this gives $\h w=U\ominus U^S$
for all such $w$.

Fix one such $w$. For any $x\in U$, choose $h\in H$ maximizing
$\langle\rho(h)x,w\rangle$. Differentiating along $\exp(sX)h$
for $X\in\h$ gives
\[
   0=\langle\dd\rho(X)\rho(h)x,w\rangle
    =-\langle\rho(h)x,\dd\rho(X)w\rangle .
\]
Thus $\rho(h)x\perp\h w$, so $\rho(h)x\in U^S$.
Since $H$ fixes $E$ pointwise, $H\cdot V^S=V$ follows.
\end{proof}

\begin{proposition}\label{suff}
Suppose \eqref{exception} holds and $\rho(a)=\sigma_v$.
Then $P_v$ is a CW subgroup of $\A$, and every CW subgroup
of $\A$ containing $L_a$ lies in $P_v$.
\end{proposition}
\begin{proof}
Let $u$ be any conjugate of $a$ and write $\rho(u)=\sigma_w$.
By Lemma~\ref{section} some $H$-translate of $w$ lies in $V^S$.
Thus $w$ is fixed by a maximal torus $S'$ of $H$, and $\rho(S')$
centralizes $\sigma_w$. The continuous map
$s\mapsto usu^{-1}s^{-1}$ from $S'$ to the finite group
$\ker\rho$ is constant and takes the identity to the identity.
Hence $S'$ centralizes $u$. Choose a conjugate $a_0\in T$
of $a$. As $\Or_{a_0}=\Or_a$, condition \textup{(ii)} of
Proposition~\ref{factor} holds for $a_0$. Thus $L_{a_0}$ and
its conjugate $L_a$ are CW. The same argument applies to
every lift of $\sigma_v$. Since $\ker\rho=Z(G)$, the remaining
elements of $P_v$ are central left translations and hence CW.

By \eqref{B} and Lemma~\ref{separate}, every CW transformation in
$\A$ belongs to $\D\cup L(G)$. A group contained in the union
of two subgroups lies in one of them. Indeed, if it met both
$\D\setminus L(G)$ and $L(G)\setminus\D$, the product of
one element from each set would lie in neither subgroup.
Since $L_a\notin\D$, any CW subgroup of $\A$ containing $L_a$
must therefore lie in $L(G)$.

Consider the image of this subgroup under $\bar\rho$.
By \eqref{exception} and \eqref{fixedcount}, we have
$\Delta_0\ne\varnothing$. For any $L_x$ in the subgroup with
$\bar\rho(L_x)\ne I_V$, conjugate $x$ into $T$ and apply
Proposition~\ref{typeB}. It follows that every nonidentity
element of the image is a negative reflection.
For distinct lines $\R v$ and $\R w$, the product
$\sigma_v\sigma_w$ is a nontrivial rotation on their span and
fixes its $(2n-1)$-dimensional orthogonal complement pointwise.
Since $n\ge2$, such a product cannot be a negative reflection.
The image is therefore $\langle\sigma_v\rangle$, and the
subgroup lies in $P_v$.
\end{proof}

\begin{remark}[Orders of the groups $P_v$]\label{orders}
For $G=\SO(2n+1)$ one has $P_v\simeq\Z_2$.
For $G=\Spin(2n+1)$ write $z=-1$ for the covering involution.
Choose an orthonormal basis $u_1,\ldots,u_{2n}$ of $v^\perp$.
In the Clifford algebra with $u_j^2=-1$, a lift of the half-turn
in the $j$th coordinate plane is $c_j=u_{2j-1}u_{2j}$.
The $c_j$ commute and satisfy $c_j^2=z$. The two lifts of
$\sigma_v$ are $\pm c_1\cdots c_n$, so either lift $a$ satisfies
$a^2=z^n$. If $z\in H$, then $P_v\simeq\Z_2$.
Otherwise $P_v\simeq\Z_4$ for odd $n$ and
$P_v\simeq\Z_2\times\Z_2$ for even $n$.
\end{remark}

\begin{lemma}\label{nonround}
The spaces satisfying \eqref{exception} are not locally round.
\end{lemma}
\begin{proof}
For $X,Y\in\m$ the curvature formula for a normal homogeneous
metric \cite[Chapter~7]{Besse} reads
\begin{equation}\label{normalcurv}
 \langle R(X,Y)Y,X\rangle
  =\|[X,Y]_\h\|^2+\tfrac14\|[X,Y]_\m\|^2 .
\end{equation}
Here $R$ denotes the curvature tensor and the subscripts
denote $Q$-orthogonal projections. It suffices to find two
linearly independent commuting vectors in $\m$. Identify
$\g$ with $\so(V)\simeq\bigwedge^2 V$ as at the start of
Section~\ref{modulesec}. Since $\so(V)$ is simple, $Q$ is then
a positive multiple of $(A,B)\mapsto-\tr(AB)$.
If $V$ has at least two nontrivial summands, choose orthonormal pairs $x_1,x_2\in V_1$ and
$y_1,y_2\in V_2$. The infinitesimal rotations
$x_1\wedge y_1$ and $x_2\wedge y_2$ have disjoint supports and
are orthogonal to the block diagonal algebra $\h$.
The same argument applies with $E$ in place of $V_2$ if $t\ge2$.

It remains to treat one nontrivial summand with $t\le1$.
Let $p$ count the positive $S$-weights of $V_\C$ and put
$r=\rank\h$. Since $t+d\ge3$, we have $d\ge2$. We claim that $p>r$.
In the adjoint case $r=d\ge2$ and there are more positive
roots than simple roots. For the little adjoint case
Table~\ref{modules} leaves only $C_r$ with $r\ge3$ and $F_4$,
with $r(r-1)$ and $12$ positive short roots, respectively.
Counting weights gives $2n+1=t+d+2p$. Hence
\[
             n-r=(t+d-1)/2+p-r\ge2 .
\]
The subspace $\talg\cap\m$ has dimension $n-r$, since $\talg$
is orthogonal to the nonzero $S$-root spaces of $\h$. It supplies
the required plane.
\end{proof}

\section{CW subgroups of the isometry group}\label{quotients}
The identity component $I^0$ of the isometry group can be larger
than $L(G)$. For example, the normal metric on $\Spin(7)/G_2$ is
round and $I^0=\SO(8)$. Outside the locally round case, the
right translations in \eqref{B} account for all the additional
isometries in $I^0$.

\begin{lemma}\label{full}
The normal metric is locally irreducible. If $\dim\B>0$, it
is not Einstein. If the metric is not locally round, then
$I^0=L(G)\B$ and every isometry normalizes $L(G)$.
\end{lemma}
\begin{proof}
On the compact simply connected cover \eqref{deckcover}, the
connected group $\widehat G$ preserves each de Rham factor.
A nontrivial splitting would therefore give an orthogonal
$\h$-invariant decomposition $\m=\m_1\oplus\m_2$ with both
summands nonzero. Every mixed plane has zero curvature, so
\eqref{normalcurv} gives $[\m_1,\m_2]=0$. The
subalgebra generated by $\m_1$ is normalized by $\h$ and
centralized by $\m_2$. It is thus a nonzero ideal of $\g$,
hence all of $\g$, which would force $\m_2$ into the centre.

For the Einstein assertion, rescale $Q$ to the negative
Killing form. Choose $Q$-orthonormal bases $\{A_i\}$ of $\h$
and $\{Y_j\}$ of $\m$. For $X\in\m$, invariance of $Q$ gives
\[
 \sum_j\|[X,Y_j]_\h\|^2
 =\sum_{i,j} Q([A_i,X],Y_j)^2
 =\sum_i\|[A_i,X]\|^2 .
\]
The Hilbert--Schmidt norm of $\ad X$ satisfies
$\|\ad X\|_{\mathrm{HS}}^2=Q(X,X)$. Hence
\[
 \sum_j\|[X,Y_j]_\m\|^2=Q(X,X)-2\sum_i\|[A_i,X]\|^2 .
\]
Summing \eqref{normalcurv} over $Y_j$ now gives the Ricci
formula of Wang and Ziller \cite[Proposition~1.2]{WZ},
\[
 \operatorname{Ric}(X,X)=
 \tfrac14 Q(X,X)+\tfrac12\sum_i\|[A_i,X]\|^2 .
\]
If $\dim\B>0$, the sum vanishes on a nonzero vector of $\m^H$
by \eqref{B}. An Einstein metric would force it to vanish on
all of $\m$, making $\h$ a proper nonzero ideal of $\g$.
This is the obstruction in \cite[Corollary~1.3]{WZ}.

Suppose now that $M$ is not locally round. Since $\ker L$ is
finite, $Q$ descends to a bi-invariant metric on $L(G)$ inducing
$g$ on $L(G)/L(H)$. The action is effective and transitive, and
$\Lie L(G)$ is simple. Thus the compact, locally irreducible space
$M$ satisfies the hypotheses of Reggiani's theorem
\cite[Corollary~1.3 and its proof]{Reg}. The stabilizer of $o$
in $L(G)$ is $L(H)$. The component of its fixed point set
through $o$ is $(N_G(H)/H)^0$, by the argument leading
to \eqref{B}. Evaluation at $o$ identifies the $L(G)$-invariant
vector fields with $\m^H$. Their flows are precisely the
one-parameter subgroups of $\B$, since the infinitesimal right
action of $X\in\m^H$ has value $-X$ at $o$. Thus
$I^0=L(G)\B$. The factors commute,
and their Lie algebras intersect trivially since $\g$ is simple.
Moreover, $\dim\B\le\dim M<\dim\g$. Hence $\Lie L(G)$ is the
unique simple ideal of largest dimension in $\Lie I$.
Conjugation by any isometry preserves this ideal and therefore
also the connected subgroup $L(G)$.
\end{proof}

\subsection{Round spaces}\label{sec:round}
\begin{proof}[Proof of Theorem~\ref{main}\textup{(i)}]
Up to scale the universal cover is a round sphere $\mathbb S(W)$.
By \eqref{deckcover} the deck group lies in the centre of the
image of $\widehat G$, which acts transitively on the sphere.
Since the round metric is Einstein, Lemma~\ref{full} applied to
the cover shows that no nonzero Killing field commutes with
this action. For any deck transformation $D\in\mathrm O(W)$,
the skew-adjoint endomorphism $D-D^t$ generates an invariant
Killing field, so $D=D^t$. The orthogonal decomposition
$W=\ker(D-I_W)\oplus\ker(D+I_W)$ is $\widehat G$-invariant.
Transitivity on the sphere forces one summand to vanish.
Thus $D=\pm I_W$. The image of $\widehat G$ is connected and
lies in $\SO(W)$, so the antipodal quotient can occur only
when $\dim W$ is even. In either model all isometries lift to
the sphere and every orthogonal map descends. Thus $I$ and
$I^0$ are the images of $\mathrm O(W)$ and $\SO(W)$, respectively.

Wolf's classification \cite[Theorems~2--4]{Wolf61} treats finite
groups on spheres. We give an argument that applies to arbitrary
subgroups on both models. For an isometry represented by
$A\in\mathrm O(W)$, the displacement at the point represented by
a unit vector $x$ is, after scaling the radius to one,
\[
 \arccos\langle x,Ax\rangle\quad\text{on }\mathbb S(W),
 \qquad
 \arccos|\langle x,Ax\rangle|\quad\text{on }\mathbb P_\R(W).
\]
In the projective case, if the absolute value is constant,
connectedness of the sphere makes the inner product itself
constant. Thus in either case polarization shows that the
isometry is CW precisely when
$A+A^t=2c_A I_W$ for some $c_A\in\R$. Since $A^t=A^{-1}$,
the recurrence $A^{j+1}=2c_AA^j-A^{j-1}$ shows that all powers
of $A$ have scalar symmetric part. In particular a single CW
transformation generates a CW subgroup.

Let $\Gamma\le I^0$ be a CW subgroup and let
$\widetilde\Gamma$ be its inverse image in $\SO(W)$.
Its real linear span
$\mathcal R$ is a unital associative algebra closed under
transpose. Every member has scalar symmetric part, so
$X^tX\in\mathcal R$, being symmetric, is itself scalar.
Consequently
\[
   X^tX=|X|^2 I_W,\qquad
   |X|=\big(\tr(X^tX)/\dim W\big)^{1/2}
   \qquad (X\in\mathcal R).
\]
This norm is multiplicative, and each nonzero $X$ has inverse
$|X|^{-2}X^t$ in $\mathcal R$. Hurwitz's theorem
\cite[Theorem~1]{Baez} and associativity identify $\mathcal R$
as a normed algebra with $\mathbb F=\R$, $\C$ or $\HH$.

For any unit vector $x\in W$, the map $X\mapsto Xx$ identifies
the standard left $\mathbb F$-module isometrically with
$\mathcal R x$. Closure under transpose makes the orthogonal
complement of $\mathcal R x$ invariant as well. Iterating,
we obtain an orthogonal identification $W=\mathbb F^k$ under
which $\widetilde\Gamma$ acts by unit left scalars. Conversely,
each such scalar has scalar symmetric part and hence constant
displacement on both models. Intersecting the resulting groups
$D_{\mathbb F}$ with $I^0$ gives the classification in $I^0$.
\end{proof}

\begin{remark}
If $\dim W$ is odd, only real scalars occur. If $4\mid\dim W$,
the quaternionic action gives nonabelian CW subgroups.
For example, on $\mathbb S^7=\Spin(7)/G_2$, unit quaternions
acting on $\HH^2$ give a three-dimensional CW subgroup of $I^0$.
The construction uses the round metric alone.
\end{remark}

\subsection{Central quotients of type AII}\label{sec:aii}
\begin{proof}[Proof of Theorem~\ref{main}\textup{(ii)}]
Put $N=2m$, where $m\ge3$, and let $\eta:\SU(N)\to G$ be the
universal covering homomorphism with kernel $K$. By the
standard embedding hypothesis we may choose an antiunitary
map $J$ on $\C^N$ with $J^2=-I_N$ so that the fixed group
$\Sp(m)$ of $\theta(g)=JgJ^{-1}$ in $\SU(N)$ satisfies
$\dd\eta(\spalg(m))=\h$. Since $H$ is connected,
$H=\eta(\Sp(m))$. By \eqref{deckcover},
\[
       \widehat M=\SU(N)/\Sp(m),\qquad M=\SU(N)/(\Sp(m)K).
\]
The stabilizer $\Sp(m)K$ of $o$ has identity component $\Sp(m)$.
The kernel of the $\SU(N)$-action is central and hence equals
$Z(\SU(N))\cap(\Sp(m)K)=K\{\pm I_N\}$.

The horizontal space at the identity is the $(-1)$-eigenspace
of $\theta_*$. In an orthonormal basis $e_1,\ldots,e_m,Je_1,\ldots,Je_m$
it contains the commuting matrices
\[
  \ii\diag(x_1,\ldots,x_m,x_1,\ldots,x_m),
       \qquad x_j\in\R,\quad \sum_{j=1}^m x_j=0 .
\]
They span a subspace of dimension $m-1\ge2$, so
\eqref{normalcurv} gives a flat plane. The standard complex
representation of $\Sp(m)$ is irreducible, so its centralizer
in $\SU(N)$ consists of scalar matrices and is finite.
Since $\dd\eta$ identifies the two centralizer Lie algebras,
$\Lie C_G(H)=0$. Now \eqref{B} gives $\B=\{1\}$, and
Lemma~\ref{full} yields $I^0=L(G)$.

\smallskip\noindent\emph{Eigenvalue multiplicities.}
Choose a maximal torus $\widehat S$ of $\Sp(m)$ with
$\eta(\widehat S)=S$ and identify its Lie algebra with $\s$
via $\dd\eta$. In a suitable basis of the form used above,
$\widehat S$ consists of the matrices $\exp X(t)$, where
\[
  X(t)=\ii\diag(t_1,\ldots,t_m,-t_1,\ldots,-t_m),
  \qquad t=(t_1,\ldots,t_m)\in\R^m .
\]
Let $\lambda_1,\ldots,\lambda_N$ denote the coordinate weights
of the diagonal torus of $\SU(N)$. We identify its Lie algebra
with $\talg$ via $\dd\eta$, taking $T$ to be its image. With
$\varepsilon_j(X(t))=t_j$, the restrictions of $\lambda_j$ and
$\lambda_{m+j}$ to $\s$ are $\varepsilon_j$ and $-\varepsilon_j$,
respectively. In particular, the two roots
\[
       \lambda_1-\lambda_2,\qquad
       \lambda_{m+2}-\lambda_{m+1}
\]
have the same nonzero restriction $\varepsilon_1-\varepsilon_2$.

Suppose $L_a$ is CW and let $A\in\SU(N)$ be a lift of $a$.
If $A$ is scalar, it belongs to every $T_\ell$. Otherwise,
conjugate $A$ into the diagonal torus, preserving the CW property.
The roots evaluate as ratios of diagonal entries, independently
of the lift. Some ratio differs from one, so $a$ is noncentral.
The Weyl group permutes the entries arbitrarily. Thus there
cannot be two disjoint pairs of indices with unequal entries in
each pair. Otherwise a permutation placing the pairs in positions
$(1,2)$ and $(m+2,m+1)$ would contradict Lemma~\ref{bound}.

Choose two unequal entries. All remaining entries must have a common
value $z$. If both chosen entries differed from $z$, we could pair
each with a different one of the remaining $N-2$ entries, again
a contradiction. Hence the multiplicities are $(N-1,1)$, as in
Wolf's description of the simply connected case
\cite[Section~5.5.4, pp.~88--89]{Wolf62}. In the original basis,
let $\ell$ be the simple eigenline of $A$. Since $\det A=1$,
the eigenvalue on $\ell$ is $z^{1-N}$. Thus $A\in T_\ell$
by \eqref{axial}.

\smallskip\noindent\emph{A common line.}
Since the kernel of the action is central, the simple eigenline of a
nonscalar lift depends only on the isometry. We show that any
two nonscalar lifts of elements of the same CW subgroup have
the same simple eigenline. Divide them by their respective
repeated eigenvalues and write the resulting matrices as
\[
    A_1=I_N+(u-1)\Pi_\ell,\qquad
    A_2=I_N+(v-1)\Pi_{\ell'},\qquad |u|=|v|=1,\quad u,v\ne1 .
\]
If $\ell\ne\ell'$, the equation $A_1A_2x=x$ implies
\[
       (A_2-I_N)x=(A_1^{-1}-I_N)x\in\ell'\cap\ell=\{0\}.
\]
Thus $\Fix(A_1A_2)=\ell^\perp\cap(\ell')^\perp$ has dimension
$N-2$. Each remaining eigenspace has dimension at most two.
Restoring the scalar factors preserves these multiplicities,
which for $N\ge6$ rules out a CW product. Hence the entire
subgroup lies in the image of a single $T_\ell$.

Conversely, fix a complex line $\ell$ and a unit vector $w\in\ell$.
The stabilizer of $w$ in $\SU(N)$ is $\SU(\ell^\perp)$.
Since $\Sp(m)$ acts transitively on the unit sphere in $\C^N$,
we have $\SU(N)=\Sp(m)\SU(\ell^\perp)$. Taking inverses gives
$\SU(N)=\SU(\ell^\perp)\Sp(m)$. Thus $\SU(\ell^\perp)$ acts
transitively on $\SU(N)/\Sp(m)$ and hence on $M$. It also
centralizes $T_\ell$, since every element of $T_\ell$ acts by
a scalar on each of $\ell$ and $\ell^\perp$. The displacement
of each such element is therefore constant on $M$, so every
subgroup of the image of $T_\ell$ is CW.
\end{proof}

\Needspace{7\baselineskip}
\begin{remark}[\cite{Wolf62,XW}]\label{rem:aii}
In Theorem~\ref{main}\textup{(ii)}, the image of $T_\ell$ in $I^0$
is a CW circle. Indeed, the natural action of $\SU(2m)$ on $M$
has finite kernel, and the preceding proof shows that every element
of the image is CW. For any subgroup $\Gamma$ of this circle,
including the circle itself, $C_I(\Gamma)^0$ acts transitively on $M$.
To see this, recall that the image of $\SU(\ell^\perp)$ acts
transitively on $M$ and commutes with the entire circle. Being
connected, it lies in $C_I(\Gamma)^0$.
\end{remark}

\subsection{The remaining spaces and their CW subgroups}
\begin{proof}[Proof of Theorem~\ref{main}\textup{(iii)}]
Assume that $M$ is neither locally round nor of type AII
as in \textup{(ii)}. By Lemma~\ref{full} and \eqref{B},
$I^0=\A$, and each of its elements has the form $L_aR_b$
with $b\in C_G(H)^0$. It commutes with $L(G)$ precisely when
$a\in Z(G)$, so $C_{I^0}(L(G))=\D$. All subgroups of $\D$
are CW by transitivity of $L(G)$.

By Lemma~\ref{separate}, every noncentral CW transformation in $I^0$
can be written as $L_x$ with $x\notin Z(G)$. Conjugate $x$ into
$T$. Proposition~\ref{regularcase} excludes the case
$\Delta_0=\varnothing$. Proposition~\ref{typeB} and
Lemma~\ref{weightlemma} now give \eqref{exception} and show that
$\bar\rho(L_x)$ is a negative reflection.

Conversely, under \eqref{exception}, Lemma~\ref{nonround} excludes
local roundness and type $B_n$ excludes the pair in \textup{(ii)}.
Proposition~\ref{suff} identifies the CW subgroups containing
a noncentral element, and Remark~\ref{orders} gives the orders
of the groups $P_v$. In each of the three cases, every CW
transformation in $I^0$ belongs to one of the CW subgroups
just described. All its powers are therefore CW. This completes
the proof of Theorem~\ref{main}.
\end{proof}

\Needspace{16\baselineskip}
\subsection{CW subgroups of the full isometry group}\label{sec:fullcw}

\begin{theorem}\label{fullcw}
Let $G,H,M$ and $g$ be as in Theorem~\ref{main}. Let $\Gamma$
be a subgroup of the full isometry group $I=\Isom(M,g)$.
\begin{enumerate}
\item If $M$ is locally round, then $\Gamma$ is CW if and only if
$\Gamma\le D_{\mathbb F}$ for some orthogonal identification
$W=\mathbb F^k$ with $\mathbb F=\R$, $\C$ or $\HH$, as in
Theorem~\ref{main}\textup{(i)}.
\item If $M$ is of type AII as in Theorem~\ref{main}\textup{(ii)},
then $\Gamma$ is CW if and only if it lies in the image of
the circle $T_\ell$ in \eqref{axial} for some complex line
$\ell\subset\C^{2m}$. In particular, every CW subgroup of $I$
in this case lies in $I^0$.
\item If \eqref{exception} holds, then $\Gamma$ is CW if and
only if $\Gamma\le C_I(L(G))$ or $\Gamma\le P_v$
for some $v\in\mathbb S(V)$.
\end{enumerate}
\end{theorem}
\begin{proof}
\emph{(i) Round spaces.}
If $\Gamma$ is CW, every element $A$ of its full inverse image
in $\mathrm O(W)$ satisfies $A+A^t=2c_A I_W$ by
Section~\ref{sec:round}. The real span of this inverse image is
again a unital algebra closed under transpose, so the same
normed algebra argument gives
$\Gamma\le D_{\mathbb F}$ for a suitable identification
$W=\mathbb F^k$. The displacement formulas there give the converse.

\smallskip\noindent\emph{(ii) Central quotients of type AII.}
The involution $\theta$ of Section~\ref{sec:aii} inverts the centre
of $\SU(2m)$ and preserves $\Sp(m)K$. Its differential is $-I$ on
the horizontal space, so it induces the geodesic symmetry at $o$
on $M$. Thus $M$ is symmetric and, by
Lemma~\ref{full}, irreducible. By Theorem~\ref{main}\textup{(ii)},
$I^0=L(G)$, so the connected isotropy group at $o$ is $L(H)$.
It has no outer automorphisms since its Lie algebra has type $C_m$.
Every nonidentity CW isometry is fixed-point-free and hence lies
in $I^0$ by Wolf's lemma \cite[Lemma~5.3.3, p.~86]{Wolf62}.
The result now follows from Theorem~\ref{main}\textup{(ii)}.

\smallskip\noindent\emph{(iii) Spaces satisfying \eqref{exception}.}
It suffices to show that every noncentral CW isometry lies in $L(G)$.
Indeed, a CW subgroup then lies in $C_I(L(G))\cup L(G)$, hence
in one of these two groups as in the proof of Proposition~\ref{suff}.
If it contains a noncentral element, it must lie in $L(G)\le I^0$
and hence in some $P_v$ by Theorem~\ref{main}\textup{(iii)}.
Conversely, $C_I(L(G))$ is CW by transitivity of $L(G)$,
and each $P_v$ is CW by Proposition~\ref{suff}.

By Lemmas~\ref{nonround} and~\ref{full}, every isometry normalizes
$L(G)$. Since $L(G)$ is connected of type $B_n$, its automorphisms
are inner. By \eqref{B}, a noncentral CW isometry therefore has the
form $L_aR_b$ with $a\notin Z(G)$ and $b\in N_G(H)$. To apply
Lemma~\ref{separate}, we shall show that $\Ad(b)|_\h$ is inner.

Put $k=\dim\Fix(\rho(a))$. Since $\rho(a)\ne I_V$ lies in $\SO(V)$
and $N=\dim V$ is odd, $k$ is odd and $1\le k\le N-2$.
For each $k$-plane $P\subset V$, choose a conjugate $u_P$ of $a$
with $\Fix(\rho(u_P))=P$, using the surjectivity of $\rho$.
By \eqref{disp}, choose $h_P\in H$ so that $(u_P,bh_P)$ is a closest pair.
Put $c_P=\rho(bh_P)$. Lemma~\ref{closest} gives
\[
 c_P P=P,\qquad \dd\rho(X)P\subseteq P
 \quad\text{if }X\in\h\text{ and }\Ad(bh_P)X=X.
\]
Indeed, both operators commute with $\rho(u_P)$.

Although $h_P$ may depend on $P$, connectedness of $H$ implies that
$\Ad(h_P)$ preserves each simple ideal of $\h$. Thus $\Ad(bh_P)$
induces the same permutation of the ideals as $\Ad(b)$.
The map $c_P$ permutes the summands $V_i$ accordingly, since
$V_i$ is spanned by $\dd\rho(X)v$ with $X\in\h_i$ and $v\in V$.
If this permutation sends $i$ to $j\ne i$, then $c_P P=P$ implies
$\dim(P\cap V_i)=\dim(P\cap V_j)$ for every $k$-plane $P$.
Yet in a coordinate $k$-plane for an adapted orthonormal basis,
exchanging a selected vector in $V_i$ with an unselected one in
$V_j$ changes the difference by two. Thus every ideal is preserved.

Rank-one ideals and those acting by a little adjoint representation
have no outer automorphisms. For any remaining ideal $\h_j$, identify
$V_j$ with $\h_j$ under the adjoint action. The induced inner
product is a positive multiple of the negative Killing form,
so every automorphism of $\h_j$ is orthogonal.
Fix a Cartan subalgebra $\mathfrak t_j$ of $\h_j$.
Choose orthogonal regular vectors $Y,Z\in\mathfrak t_j$ such that
\[
 \langle\omega Y,Z\rangle\ne0
 \quad\text{for every nonscalar automorphism $\omega$ of the root system.}
\]
Indeed, choose $Y$ off the root hyperplanes, coroot lines and real
eigenspaces of those finitely many $\omega$. Then none of the root
hyperplanes or $(\omega Y)^\perp$ contains $Y^\perp$ in $\mathfrak t_j$,
so we can choose $Z$ there avoiding all of them.

Choose a $\mathfrak t_j$-invariant $k$-plane $P$ containing $Y$
and orthogonal to $Z$. To do this, decompose $\{Y,Z\}^\perp$ in $V$
into real root planes of $\h_j$ and lines fixed by $\mathfrak t_j$.
Pair all but one of these lines to obtain, together with the root
planes, $(N-3)/2$ mutually orthogonal invariant planes. Adjoin any
$(k-1)/2$ of them to $\R Y$ to obtain $P$.
The infinitesimal stabilizer of $P$ in $\h_j$ is exactly
$\mathfrak t_j$. Indeed, if $X\in\h_j$ preserves $P$, it preserves
$P^\perp$ as well. Thus $[X,Y]\in P$ and $[X,Z]\in P^\perp$.
On a root plane contained in $P$, the component of $[X,Z]$
vanishes, so the invertibility of $\ad Z$ on this plane forces
the corresponding component of $X$ to vanish. On a root plane
in $P^\perp$, the same argument applies to $[X,Y]$ and $\ad Y$.
Thus $X\in\mathfrak t_j$.

For this $P$, put $\psi=\Ad(bh_P)|_{\h_j}$.
Since $c_P P=P$ and $c_P\,\dd\rho(X)c_P^{-1}=\dd\rho(\psi X)$ for
$X\in\h_j$, $\psi$ preserves the stabilizer $\mathfrak t_j$.
The closest pair condition above gives
$\h_j^\psi=\{X\in\h_j:\psi X=X\}\subseteq\mathfrak t_j$.
On $V_j\simeq\h_j$, the orthogonal map $\psi^{-1}(c_P|_{V_j})$
commutes with the adjoint action, so $c_P|_{V_j}=\pm\psi$ by absolute
irreducibility. Since $c_P Y\in P$ and $Z\perp P$, we have
$\langle\psi Y,Z\rangle=0$.
As $\psi$ preserves $\mathfrak t_j$, it induces the root system
automorphism $\alpha\mapsto\alpha\circ\psi^{-1}$. Under the
identification of $\mathfrak t_j^*$ with $\mathfrak t_j$ via the
invariant inner product, this automorphism is precisely
$\psi|_{\mathfrak t_j}$. The choice of $Y,Z$ therefore forces
this restriction to be scalar, hence $\pm I$ by orthogonality.
If the sign were negative, $\psi$ would interchange the conjugate
root lines for $\alpha$ and $-\alpha$. On each real root plane
it would therefore be an orthogonal antilinear map of a complex
line, hence a reflection. Its fixed line would contradict
$\h_j^\psi\subseteq\mathfrak t_j$.
Thus $\psi$ fixes $\mathfrak t_j$ pointwise and is inner.
Indeed, write $e^{\ii c_\alpha}$ for the scalar by which $\psi$
acts on each simple root line. The simple roots form a basis of
$\mathfrak t_j^*$, so some $D\in\mathfrak t_j$ satisfies
$\alpha(D)=c_\alpha$ for every simple root $\alpha$. Then $\psi$
and $\Ad(\exp D)$ agree on the simple root lines and their
conjugates, which generate $(\h_j)_\C$.

The choice of $P$ may depend on $j$, but $\Ad(h_P)$ is inner on each ideal.
Hence $\Ad(b)|_\h$ is inner on every ideal. Since $H$ is connected,
$\Ad(H)|_\h=\operatorname{Int}(\h)$, so some $h_0\in H$ makes
$b'=bh_0^{-1}$ centralize $H$. Now $R_{b'}=R_b$ and
Lemma~\ref{separate} gives $b'\in Z(G)$. Thus
$L_aR_b=L_{a(b')^{-1}}\in L(G)$, as required.
\end{proof}

\begin{remark}\label{rem:exceptional-circles}
Under \eqref{exception}, every CW circle lies in $\B$.
Indeed, each $P_v$ is finite, and the identity component of
$C_I(L(G))$ is $\B$. Conversely, every circle in $\B$ is CW.
Since $\Lie\B\simeq\so(E)$, a CW circle exists precisely when
$t\ge2$.
\end{remark}

\section{Isometries and orbit spaces of quotients}\label{finite}
\subsection{The connected centralizer of the deck group}

Throughout this section, unless otherwise stated, $M$ is
simply connected and $\Gamma\le I$ acts freely and properly
discontinuously on $M$. Write $p:M\to X=\Gamma\backslash M$
for the quotient map and $C=C_I(\Gamma)^0$ for the identity
component of the centralizer of $\Gamma$. Since $M$ is compact,
$\Gamma$ is finite. Conjugation by $N_I(\Gamma)^0$ fixes each
element of $\Gamma$ by connectedness, so $N_I(\Gamma)^0=C$.

The next proposition combines Wolf's covering formulas
\cite[Section~17, p.~141]{Wolf68} with his homogeneity criterion
\cite[Th\'eor\`emes~1 and~2]{Wolf60}
and \cite[Section~2.2]{Wolf62}. We follow the formulation of
Yan and Zhang \cite[Proposition~3.1]{YZ}.

\begin{proposition}\label{lift}
The map $p$ is the universal Riemannian covering and
$\pi_1(X)\simeq\Gamma$. Moreover,
\begin{equation}\label{normalizer}
 \Isom(X)\simeq N_I(\Gamma)/\Gamma,\qquad
 \Isom(X)^0\simeq C/(C\cap\Gamma).
\end{equation}
The quotient $X$ is homogeneous if and only if $C$ acts
transitively on $M$. In particular, if $X$ is homogeneous,
then $\Gamma$ is a CW subgroup.
\end{proposition}

Suppose now that \eqref{exception} and \eqref{failure} hold.
To show that $\Gamma\le C$, we first identify the connected
centralizer of a lift $a$ of $\sigma_v$. Put
\[
    K_v=\{k\in G:\rho(k)v=v\},\qquad B_H=C_G(H)^0 .
\]
Here $K_v$ is the stabilizer of the vector $v$. The stabilizer of
the line $\R v$ also contains elements sending $v$ to $-v$.
By \eqref{B}, $R(B_H)=\B$. Define the homomorphism
\[
     \Phi:K_v\times B_H\longrightarrow I,\qquad
                       (k,b)\longmapsto L_kR_b .
\]

\begin{proposition}\label{centralizer}
Under \eqref{exception} and \eqref{failure} we have
\begin{align}
 K_v&=C_G(a)^0,\qquad
 C=\Phi(K_v\times B_H)=L(K_v)\B,\qquad \Gamma\le C,
       \label{cent}\\
 \ker\Phi&=\{(z,b)\in Z(G)\times B_H:zb^{-1}\in H\}.
       \label{productkernel}
\end{align}
Consequently,
$\Isom(X)^0\simeq C/\Gamma\simeq(K_v\times B_H)/\Phi^{-1}(\Gamma)$.
\end{proposition}
\begin{proof}
The group $K_v$ is connected. For $G=\SO(V)$ it is
$\SO(v^\perp)$. For $G=\Spin(V)$ it is $\Spin(v^\perp)$,
since this subgroup maps onto $\SO(v^\perp)$ and contains
$\ker\rho$. Every element of $\rho(K_v)$ commutes with
$\sigma_v=\rho(a)$. Thus the map $k\mapsto kak^{-1}a^{-1}$
takes $K_v$ into the finite group $\ker\rho$ and is identically
$1$. Conversely, $\rho(C_G(a)^0)$ preserves the $+1$-eigenspace
$\R v$ of $\sigma_v$ and, by connectedness, fixes $v$.
This proves the first equality in \eqref{cent}.

By \eqref{failure}, $L_a\in\Gamma$ and every element of $\Gamma$
is $L_z$ or $L_{za}$ for some $z\in Z(G)$. By
Lemmas~\ref{nonround} and~\ref{full}, $I^0=L(G)\B$.
Each $L_z$ centralizes this group, so $C=C_I(L_a)^0$. On
$\Lie I=\Lie L(G)\oplus\Lie\B$, conjugation by $L_a$ acts
as $\Ad(a)$ on the first summand and as the identity on the
second. Its fixed subalgebra is $\Lie L(K_v)\oplus\Lie\B$.
The corresponding connected subgroup is $L(K_v)\B$. It contains
$\Gamma$ because both $a$ and the elements of $Z(G)$ fix $v$
under $\rho$. In fact $\Gamma\le Z(C)$, since $C$ centralizes
$\Gamma$ by definition.

If $\Phi(k,b)=1$, then $L_k=R_b^{-1}$ commutes with $L(G)$.
As $\ker L$ is finite and $G$ is connected, $k$ is central.
Evaluation at $o$ gives $kb^{-1}\in H$. Conversely, these
conditions imply that $\Phi(k,b)$ commutes with the transitive
group $L(G)$ and fixes $o$, so it is the identity. This proves
\eqref{productkernel}. The formula for $\Isom(X)^0$ follows
from Proposition~\ref{lift}.
\end{proof}

\subsection{The orbit space and the homogeneity criterion}

We pass from orbits in $G/H$ to orbits on the unit sphere by
identifying $K_v\backslash G$ with $\mathbb S(V)$. The use of
the vector stabilizer here keeps $v$ and $-v$ distinct in
$K_v\backslash G$.

\begin{proposition}\label{orbits}
Under \eqref{exception} and \eqref{failure}, the orbit space
$\Isom(X)^0\backslash X$ and the cohomogeneity of $X$ are
given by \eqref{quotball} and \eqref{cohom}, respectively.
In particular, $X$ is not homogeneous.
\end{proposition}
\begin{proof}
Since $\Gamma\le C$, the projection $p$ induces a
homeomorphism $C\backslash M\to\Isom(X)^0\backslash X$.
Consider the map
\[
              w:G\longrightarrow \mathbb S(V),\qquad
              w(x)=\rho(x)^{-1}v .
\]
It identifies $K_v\backslash G$ with $\mathbb S(V)$, and
\[
 w(xhb^{-1})=\rho(b)\rho(h)^{-1}w(x)
                   \qquad (h\in H,\ b\in B_H).
\]
The covering $\rho$ identifies the Lie algebras of the
centralizers of $H$ and $\rho(H)$. Thus \eqref{centralrep}
gives $\rho(B_H)=\SO(E)$, acting trivially on $U$. We obtain
\begin{equation}\label{orbit}
 \Isom(X)^0\backslash X
   \simeq C\backslash M
   \simeq \big(\rho(H)\SO(E)\big)\backslash\mathbb S(V).
\end{equation}
Indeed, if $w(y)=\rho(b)\rho(h)^{-1}w(x)$, then
$w(y)=w(xhb^{-1})$, so $y=kxhb^{-1}$ for some $k\in K_v$.
Conversely, every such $y$ gives the same orbit. This proves
bijectivity, and the induced map is a homeomorphism by compactness
of the source and the Hausdorff property of the target.
Since $\Gamma\le C$, corresponding orbits have the same inverse
image in $G$ under $p\circ\pi$ and $w$. Both maps are
submersions, so the codimensions agree.

By Lemma~\ref{section}, $\mathbb S(E\oplus U^S)$ meets every
$\rho(H)\SO(E)$-orbit in $\mathbb S(V)$. Applying
Lemma~\ref{torusorbits} to the action of $H$ on $U$ gives
\[
              (H\cdot u)\cap U^S=\W_H\cdot u
                         \qquad(u\in U^S).
\]
Since $\rho(H)$ and $\SO(E)$ act on complementary summands,
each orbit meets the smaller sphere in a single
$\SO(E)\times\W_H$-orbit. The induced map of orbit spaces is
a continuous bijection from a compact space to a Hausdorff
space, proving \eqref{quotball}.

To describe this space more explicitly, write a point of
the smaller sphere as $e'+u$ with $e'\in E$, $u\in U^S$
and $\|e'\|^2+\|u\|^2=1$.
\begin{enumerate}
\item If $t=0$, the orbit space is $\W_H\backslash\mathbb S(U^S)$.
\item If $t=1$, write $e'=s e_0$ for a fixed unit vector
$e_0\in E$. The group $\SO(E)$ is trivial, so the coordinate
$s\in[-1,1]$ is unchanged. For $|s|<1$ the direction of $u$
determines a point of $\W_H\backslash\mathbb S(U^S)$, while at each
endpoint $u=0$. The orbit space is therefore the suspension
of $\W_H\backslash\mathbb S(U^S)$.
\item If $t\ge2$, the group $\SO(E)$ acts transitively on
each sphere of positive radius in $E$. Since $\|e'\|$ is
determined by $u$, projection onto $U^S$ identifies the orbit
space with $\W_H\backslash\overline B(U^S)$, where
$\overline B(U^S)=\{u\in U^S:\|u\|\le1\}$.
\end{enumerate}

Every $H$-orbit in $U$ meets $U^S$. For each $u\in U^S$ the
tangent space $\h u$ to $H\cdot u$ is orthogonal to $U^S$, and
$\h u=U\ominus U^S$ for generic $u\in U^S$ by
Lemma~\ref{section}. Thus the maximal orbit dimension in
$U$ is $\dim U-d$. The maximal $\SO(E)$-orbit dimension is $0$ for $t=0$
and $t-1$ for $t\ge1$. For $t=0$ we normalize a generic
nonzero $u\in U^S$. For $t\ge1$ we add a nonzero vector of $E$
before normalizing. In either case the resulting unit vector
attains both maxima. Subtracting their sum from
$\dim V-1$ gives \eqref{cohom}. Since
$t+d\ge3$ and $d>0$, the cohomogeneity is positive in every
case. Thus $C$ is not transitive and Proposition~\ref{lift}
excludes homogeneity.
\end{proof}

\Needspace{7\baselineskip}
\begin{proof}[Proof of Theorem~\ref{hom}]
Suppose that $\Gamma$ is a CW subgroup and that $X$ is nonhomogeneous.
If $M$ were symmetric, then $X$ would be homogeneous by
\cite[Theorem~6.1]{Wolf62}. This excludes cases \textup{(i)} and
\textup{(ii)} of Theorem~\ref{main}.
If $\Gamma$ centralized $L(G)$, the transitive action of $L(G)$
on $M$ would descend to a transitive action on $X$.
Thus $\Gamma$ contains a noncentral element.

Since $\Gamma\le I^0$, Theorem~\ref{main}\textup{(iii)} now yields
\eqref{exception} and $\Gamma\le P_v$ for some $v\in\mathbb S(V)$.
By the same theorem, any noncentral element of $\Gamma$ has the
form $L_a$ with $\rho(a)=\sigma_v$. This proves \eqref{failure}.

Conversely, assume \eqref{exception} and \eqref{failure}.
By Proposition~\ref{suff}, $P_v$ is a CW subgroup, and hence so is
$\Gamma$. Proposition~\ref{orbits} gives the orbit space
\eqref{quotball} and the cohomogeneity \eqref{cohom} of $X$.
In particular, $X$ has positive cohomogeneity and is therefore
nonhomogeneous.

Proposition~\ref{lift} identifies $\pi_1(X)$ with $\Gamma$.
Since $\Gamma\le C=L(C_G(a)^0)\B$ by Proposition~\ref{centralizer},
the formula for $\Isom(X)^0$ in \eqref{normalizer} reduces to
\eqref{quotgroup}.

It remains to prove that $\chi(X)=0$. By \eqref{exception}, $\dim V^S\ge3$.
A maximal torus of $\SO(V)$ fixes only a line, so $\rho(S)$ is
not maximal and hence $\rank H<\rank G$.

Choose $Y\in\g$ whose one-parameter subgroup is dense in a maximal
torus $T$ of $G$. If the induced vector field on $M$ vanished at
$xH$, its flow would fix $xH$. By density, $T$ would then lie in
$xHx^{-1}$, contradicting $\rank H<\rank G$. The Poincar\'e--Hopf
theorem therefore gives $\chi(M)=0$, which also follows from the
unequal-rank case of the Hopf--Samelson theorem \cite{HS}.
Since $p:M\to X$ is a covering of degree $|\Gamma|$, we have
$\chi(M)=|\Gamma|\chi(X)$ and hence $\chi(X)=0$.
\end{proof}

\Needspace{9\baselineskip}
\begin{remark}\label{rem:fullquotient}
Under \eqref{exception}, Theorem~\ref{hom} remains valid with
$\Gamma\le I$ in place of $\Gamma\le I^0$. Indeed, if $\Gamma$
is CW and $X$ is nonhomogeneous, then $\Gamma$ cannot centralize
$L(G)$, since otherwise $L(G)$ would act transitively on $X$.
Theorem~\ref{fullcw}\textup{(iii)} therefore gives
$\Gamma\le P_v\le L(G)\le I^0$ for some $v\in\mathbb S(V)$.
Conversely, \eqref{failure} itself implies $\Gamma\le I^0$.
Thus both implications and the formulas for $X$ follow from
Theorem~\ref{hom}.
\end{remark}

\subsection{Isometry groups of quotients}

\begin{corollary}\label{noncentralgroups}
Suppose \eqref{exception} and \eqref{failure} hold.
Then $\pi_1(X)$ is isomorphic to $\Z_2$, $\Z_4$ or
$\Z_2\times\Z_2$. If $\Gamma=P_v$, then
\begin{equation}\label{largest}
 \Isom(X)^0\simeq
 \big(\SO(2n)/\{\pm I_{2n}\}\big)\times\SO(t).
\end{equation}
\end{corollary}
\begin{proof}
The possibilities for $\pi_1(X)\simeq\Gamma$ follow from
Remark~\ref{orders}. Suppose $\Gamma=P_v$. The map
\[
 L(\ker\rho)\backslash M\longrightarrow\SO(V)/\rho(H),\qquad
                [xH]\longmapsto\rho(x)\rho(H)
\]
is bijective, since two representatives have the same image
exactly when they differ by left multiplication by an element
of $\ker\rho$ and right multiplication by an element of $H$.
It is an isometry for the corresponding normal metrics, as
$\dd\rho$ identifies the horizontal spaces isometrically.
Dividing further by the image of $P_v$ gives
\[
 P_v\backslash M\simeq
             \langle\sigma_v\rangle\backslash\SO(V)/\rho(H).
\]
To determine the effective action, consider the surjection
\[
 K_v\times B_H\longrightarrow \SO(v^\perp)\times\SO(E),
 \qquad (k,b)\longmapsto
       \big(\rho(k)|_{v^\perp},\rho(b)|_E\big).
\]
If $\Phi(k,b)\in P_v$, then $\Phi(k,b)=L_{a'}$ for some
$a'\in K_v$ with $\rho(a')\in\{I_V,\sigma_v\}$. Applying
\eqref{productkernel} to $((a')^{-1}k,b)$ gives
$\rho(k)=\rho(a')$ and $\rho(b)\in\rho(H)$. Since $\rho(H)$
and $\SO(E)$ intersect trivially, $\rho(b)=I_V$.
Conversely, if $\rho(k)\in\{I_V,\sigma_v\}$ and $\rho(b)=I_V$,
then $b$ is central and $L_kR_b=L_{kb^{-1}}\in P_v$.
Thus $\Phi^{-1}(P_v)$ is precisely the inverse image of
$\{(\pm I_{v^\perp},I_E)\}$ under the displayed surjection.
Proposition~\ref{centralizer} now gives \eqref{largest}.
\end{proof}

\begin{remark}\label{propergamma}
The only possibility for $\Gamma$ to be a proper subgroup of
$P_v$ in \eqref{failure} is that $P_v\simeq\Z_2\times\Z_2$
and $\Gamma=\langle L_a\rangle$ has order two. Here
$G=\Spin(2n+1)$, $n$ is even and the covering involution
$z=-1$ does not lie in $H$. In this case
\[
 \Isom(X)^0\simeq
 \begin{cases}
 \Spin(2n)/\langle a\rangle,&t\le1,\\[2pt]
 \big(\Spin(2n)\times\Spin(t)\big)/
       \langle(a,1),(z,z)\rangle,&t\ge2 .
 \end{cases}
\]
Indeed, $a\in Z(K_v)$ and $a^2=1$ by \eqref{cent} and
Remark~\ref{orders}. For $t\le1$ the group $B_H$ is trivial.
For $t\ge2$ the connected group $\Spin(E)$ maps onto $\SO(E)$
and contains $z$, so it is the full inverse image of $\SO(E)$.
This includes $t=2$. Since $\rho(B_H)=\SO(E)$, equality of
dimensions gives $B_H=\Spin(E)$. Here $z$ denotes the covering
involution in either spin group.

By \eqref{productkernel}, a pair $(z',b)$ in $\ker\Phi$
satisfies $z'\in Z(G)$ and $z'b^{-1}\in H$. It follows that
$\rho(b)\in\rho(H)\cap\SO(E)=\{I_V\}$. Thus $z'b^{-1}$ belongs
to $H\cap\ker\rho=\{1\}$, giving $z'=b$. The kernel is trivial
for $t\le1$ and equals $\langle(z,z)\rangle$ for $t\ge2$.
In either case $\Phi^{-1}(\Gamma)$ is generated by $\ker\Phi$
and $(a,1)$.
\end{remark}

\section{Spin lifts, displacement and oriented real flags}\label{sec:lifts}

Corollary~\ref{noncentralgroups} gives three possibilities for
$\pi_1(P_v\backslash M)$. In Section~\ref{sec:spin} we distinguish
them using the weights in \eqref{exception} and the parity of
$n$. Section~\ref{sec:displacement} gives a single formula for
the displacement of a negative reflection and both of its lifts.
Section~\ref{flags} treats the CW involutions on oriented real
flag manifolds constructed by Yan and Zhang \cite{YZ}.

\subsection{Spin lifts and the fundamental group of \texorpdfstring{$P_v\backslash M$}{the quotient}}\label{sec:spin}

\noindent\emph{The orthogonal representation.}
Choose a nonempty list $V_1,\ldots,V_\ell$ of modules from
Table~\ref{modules}. For each $V_i$ take a separate compact
connected simple group $J_i$ of adjoint type, even if two of
the modules are isomorphic. Here \emph{of adjoint type} means that
$Z(J_i)=\{1\}$. The action of $J_i$ on $V_i$ may be either
the adjoint or the little adjoint representation. In both
cases the highest weight lies in the root lattice, so the
representation descends to $J_i$. Its kernel is discrete
and central, hence trivial. Choose a maximal torus $S_i$
of $J_i$ and put
\[
 d_i=\dim V_i^{S_i},\qquad d=\sum_{i=1}^{\ell}d_i .
\]
Let $J=\prod_{i=1}^{\ell}J_i$ act on $U=\bigoplus_{i=1}^{\ell}V_i$
with $J_i$ acting only on $V_i$. Adjoin a trivial summand $E$
of dimension $t$ and assume that
\begin{equation}\label{ex:input}
 V=E\oplus U,\qquad N=\dim V=2n+1,\qquad n\ge2,\qquad t+d\ge3.
\end{equation}
Write $\iota:J\hookrightarrow\SO(V)$ for the resulting inclusion
and identify $J$ with its image. Let
\[
 \rho:\Spin(V)\longrightarrow\SO(V),\qquad
 \ker\rho=\{1,z\},\quad z=-1,\qquad H=(\rho^{-1}(J))^0 .
\]
As in \eqref{deckcover}, $\rho(H)=J$. A maximal torus $S$ of
$H$ can be chosen so that $\rho(S)=\prod_i S_i$. Hence
$\rank H=\sum_i\rank J_i$, $V^H=E$ and $\dim U^S=d$.
Since a maximal torus of $\SO(V)$ fixes only a line, the
inequality $\dim V^S=t+d\ge3$ implies that $H$ is proper.
Thus $(\Spin(V),H)$ satisfies~\eqref{exception}.

Conversely, under \eqref{exception} the image of each simple
ideal integrates to the adjoint group $J_i$ on its own summand.
The factors act on disjoint summands and $H$ is connected,
so $\rho(H)=\prod_i J_i$. If the given presentation is
$\SO(V)/J$ and this space is simply connected, then
$\rho^{-1}(J)$ is connected by \eqref{deckcover}. Thus the
spin presentation includes all simply connected spaces
satisfying~\eqref{exception}.

\medskip
\noindent\emph{The two covering maps.}
For $v\in\mathbb S(V)$ let
\[
 M=\Spin(V)/H,\qquad Y=\SO(V)/J,\qquad X=P_v\backslash M .
\]
Give $Y$ a normal homogeneous metric and $M$ its pullback
under $p_1(xH)=\rho(x)J$. Give $X$ the quotient metric.
By \eqref{pi1} and Lemma~\ref{full}, $M$ is simply connected
and locally irreducible. Theorems~\ref{main} and~\ref{hom} show
that $P_v$ acts freely by CW transformations and that $X$ is
nonhomogeneous. All choices of $v$ give isometric quotients,
since the left action of $\Spin(V)$ conjugates the groups $P_v$.
As shown in the proof of Corollary~\ref{noncentralgroups},
the universal covering $p:M\to X$ factors as
\[
 M\xrightarrow{\ p_1\ }Y\xrightarrow{\ p_2\ }
 \langle\sigma_v\rangle\backslash Y\simeq X,\qquad
 p_2(y)=[y].
\]
The map $p_1$ has deck group $L(\ker\rho)=\langle L_z\rangle$.
It is an isometry if $z\in H$ and a double covering otherwise.
The map $p_2$ is always a double covering. Indeed, if
$\sigma_v$ fixed $p_1(xH)$, then for a lift $a$ of $\sigma_v$
we would have $axH=z^j xH$ for some $j\in\{0,1\}$. The
noncentral element $L_{z^{-j}a}$ of $P_v$ would fix $xH$,
contrary to freeness. The deck groups fit into the exact sequence
\begin{equation}\label{deckextension}
 1\longrightarrow \langle L_z\rangle
 \longrightarrow P_v
 \xrightarrow{\ \bar\rho\ }\langle\sigma_v\rangle
 \longrightarrow 1 .
\end{equation}
Writing $\mathbf 1_{\{t=0\}}$ for the indicator of $t=0$, we
obtain from Theorem~\ref{hom} and Corollary~\ref{noncentralgroups}
\begin{equation}\label{ex:invariants}
 \begin{aligned}
 \dim X&=\binom N2-\sum_i\dim J_i,\qquad
 \operatorname{cohom}(X)=d-\mathbf 1_{\{t=0\}},\\
 \Isom(X)^0&\simeq
 \big(\SO(N-1)/\{\pm I_{N-1}\}\big)\times\SO(t).
 \end{aligned}
\end{equation}

\noindent\emph{The lifting obstruction.}
Whether $L_z$ is trivial depends on the inclusion
$\iota:J\hookrightarrow\SO(V)$. By \eqref{pi1}, $Y$ is simply
connected precisely when $\iota_*$ is surjective. The inclusion
$\iota$ lifts to $\Spin(V)$ precisely when $\iota_*$
vanishes. Since $\pi_1(\SO(V))\simeq\Z_2$, these are the only
possibilities.

Let $\mathcal Q_i$ be the root lattice of $J_i$ relative to
$S_i$. Choose positive roots and let $\Lambda_i^+$ be the set
of positive weights of $(V_i)_\C$. For the adjoint module these
are all positive roots, and for the little adjoint module they
are the positive short roots. Put
\[
             \lambda_i=\frac12\sum_{\beta\in\Lambda_i^+}\beta .
\]
Changing the positive system replaces some weights by their
negatives, so the class of $\lambda_i$ modulo $\mathcal Q_i$
is independent of this choice.

\Needspace{21\baselineskip}
\begin{theorem}[Spin lifting criterion and fundamental group]\label{thm:spinlift}
Let $\iota:J\hookrightarrow\SO(V)$ be the representation constructed
in Section~\ref{sec:spin} from the modules in Table~\ref{modules},
subject to \eqref{ex:input}. The following conditions are equivalent.
\begin{enumerate}
\item There is a Lie group homomorphism
$\widehat\iota:J\to\Spin(V)$ with $\rho\circ\widehat\iota=\iota$.
\item $\lambda_i\in\mathcal Q_i$ for every $i$.
\item $z\notin H$, or equivalently, $\rho|_H:H\to J$ is an
isomorphism.
\end{enumerate}
Table~\ref{ex:lift} gives condition \textup{(ii)} for each
simple factor. For every $v\in\mathbb S(V)$ we have
\begin{equation}\label{ex:groups}
 \pi_1(X)\simeq P_v\simeq
 \begin{cases}
 \Z_2, &\lambda_i\notin\mathcal Q_i\text{ for some }i,\\
 \Z_4, &\lambda_i\in\mathcal Q_i\text{ for all }i,\quad N\equiv3\pmod4,\\
 \Z_2\times\Z_2, &\lambda_i\in\mathcal Q_i\text{ for all }i,\quad N\equiv1\pmod4 .
 \end{cases}
\end{equation}
\end{theorem}

\begin{table}[!htbp]
\centering\small
\caption{Spin lifting criteria for a simple factor $J_i$ of rank $s$.}\label{ex:lift}
\renewcommand{\arraystretch}{1.13}
\begin{tabular*}{.88\linewidth}{@{\extracolsep{\fill}}lll@{}}
\toprule
Type & Adjoint module & Little adjoint module\\ \midrule
$A_s$ & $s$ even & ---\\
$B_s$, $s\ge2$ & never & never\\
$C_s$, $s\ge2$ & $s\equiv0,3\pmod4$ & $s\equiv0,1\pmod4$\\
$D_s$, $s\ge4$ & $s\equiv0,1\pmod4$ & ---\\
$E_6,E_8$ & always & ---\\
$E_7$ & never & ---\\
$F_4,G_2$ & always & always\\
\bottomrule
\end{tabular*}
\end{table}

\begin{proof}
We derive the compact form of the cocharacter criterion of
Joshi and Spallone \cite[Proposition~2]{JoshiSpallone} and apply
it to each simple factor $J_i$.

\smallskip\noindent
\emph{Loops in the maximal tori.}
The inclusion $\iota$ lifts through $\rho$ if and only if
the following homomorphism is trivial.
\[
 \iota_*:\pi_1(J)=\prod_i\pi_1(J_i)
            \longrightarrow\pi_1(\SO(V))\simeq\Z_2 .
\]
The lift fixing the identity is automatically a
homomorphism. Indeed, the maps $(x,y)\mapsto\widehat\iota(xy)$
and $(x,y)\mapsto\widehat\iota(x)\widehat\iota(y)$ lift the same
map on the connected space $J\times J$ and agree at $(1,1)$.

The classes of loops in the maximal tori $S_i$ of the simple
factors generate $\pi_1(J)$. To see this, take the simply connected cover of $J_i$.
Its kernel is central and lies in the maximal torus above $S_i$.
Joining the identity to each kernel element inside this torus
and projecting to $S_i$ gives representatives of all classes in
$\pi_1(J_i)$. Every class in $\pi_1(S_i)$, in turn, is represented
by a cocharacter $\nu:\mathbb S^1\to S_i$.

For a weight $\beta$ define the integer $\langle\beta,\nu\rangle$
by $\beta(\nu(e^{\ii\theta}))=e^{\ii\langle\beta,\nu\rangle\theta}$,
viewing $\beta$ as a character of $S_i$. Each pair
$\{\beta,-\beta\}$ of nonzero weights occurs with multiplicity
one and determines a real two-plane. On this plane $\nu$ winds
$\langle\beta,\nu\rangle$ times, up to the choice of orientation.
The loop fixes $V_i^{S_i}$, $E$ and every $V_j$ with $j\ne i$
pointwise.
A full turn in any one plane represents the generator of
$\pi_1(\SO(V))$. Thus, viewing $\nu$ as a loop in $J$, we obtain
\[
 \iota_*[\nu]=
 \sum_{\beta\in\Lambda_i^+}\langle\beta,\nu\rangle
 =\langle 2\lambda_i,\nu\rangle\quad\text{in }\Z_2 .
\]
Since $J_i$ is of adjoint type, the character lattice of $S_i$ is
$\mathcal Q_i$ and the cocharacter lattice is its integral dual.
Consequently $\langle 2\lambda_i,\nu\rangle$ is even for all
$\nu$ precisely when $\lambda_i\in\mathcal Q_i$. This proves
the equivalence of \textup{(i)} and \textup{(ii)}.

\smallskip\noindent
\emph{The covering involution.}
If a lift exists, then
\[
       \rho^{-1}(J)=\widehat\iota(J)\ \sqcup\ z\widehat\iota(J).
\]
The two sets are disjoint because $\rho$ is injective on the
lifted image. Both are compact and connected, so the first is
$H$ and $z\notin H$. Conversely, if $z\notin H$, the surjection
$\rho|_H$ has trivial kernel and its inverse gives the lift.
This proves the equivalence with \textup{(iii)}. If $\lambda_i\notin\mathcal Q_i$
for some $i$, there is a loop in $J_i$ whose lift starting
at $1$ ends at $z$.
It follows that $z\in H$ and $\rho^{-1}(J)=H$.

Take either lift $a$ of $\sigma_v$. By \eqref{deckextension}
and Remark~\ref{orders}, $P_v=\langle L_a,L_z\rangle$ and
$L_a^2=L_z^n$, where $n=(N-1)/2$. If $z\in H$, then $L_z=1$
and $P_v$ has order two. Otherwise $L_z$ is a nontrivial
central involution. For odd $n$, the equality $L_a^2=L_z$
makes $P_v$ cyclic of order four. For even $n$, the elements
$L_a$ and $L_z$ are distinct commuting involutions, since
their images under $\bar\rho$ are different. This gives
\eqref{ex:groups}, as $M$ is the universal cover of $X$.

\smallskip\noindent
\emph{Evaluation of the half-sums.}
We verify Table~\ref{ex:lift} in the standard coordinates for
the classical root systems \cite[Chapter~VI]{Bourbaki}. In type
$A_s$ the half-sum is $(s,s-2,\ldots,-s)/2$. Its coordinates
sum to zero. They are all integral precisely when $s$ is even. In type
$B_s$ the root lattice is $\Z^s$, whereas the adjoint and
little adjoint half-sums are
\[
 (s-\tfrac12,s-\tfrac32,\ldots,\tfrac12)
 \qquad\text{and}\qquad
 (\tfrac12,\ldots,\tfrac12),
\]
respectively. Neither lies in the root lattice.

In types $C_s$ and $D_s$ the root lattice consists of integral
vectors with even coordinate sum. The adjoint half-sums are
$(s,s-1,\ldots,1)$ and $(s-1,\ldots,1,0)$, respectively.
The short roots of $C_s$ are the roots $\pm e_i\pm e_j$
with $i<j$, so the second vector also gives the little
adjoint half-sum for $C_s$. The two coordinate sums are
$s(s+1)/2$ and $s(s-1)/2$, which are even precisely for
$s\equiv0,3\pmod4$ and $s\equiv0,1\pmod4$, respectively.

In the exceptional types each simple reflection permutes the
positive roots other than its own simple root and preserves
root lengths. It therefore changes $\lambda_i$ by zero or by
the negative of that simple root. Thus the pairing of
$\lambda_i$ with every simple coroot is integral. Its class
in the weight lattice modulo the root lattice has order
dividing two, since $2\lambda_i\in\mathcal Q_i$. The indices
of the root lattices in types $E_6,E_8,F_4,G_2$ are $3,1,1,1$,
respectively, so this class vanishes in all four types.

In type $E_7$ the simple root at the minuscule node has
coefficient one in the highest root. Its coefficient in every
positive root is therefore zero or one. Deleting the node
leaves a subsystem of type $E_6$, accounting for exactly
$36$ of the $63$ positive roots. The coefficient of the
deleted simple root in $\lambda_i$ is consequently
$(63-36)/2=27/2$, which rules out a lift.
\end{proof}

\subsection{Displacement of negative reflections and their lifts}\label{sec:displacement}

Let $\kappa$ denote the Killing form of $\so(V)$, where $N=\dim V=2n+1$.
Since $\kappa(A,B)=(N-2)\tr(AB)$, our normalization is
\[
 Q_0(A,B)=-\tfrac12\tr(AB)=-\frac{\kappa(A,B)}{2(N-2)}
 \qquad (A,B\in\so(V)).
\]
Equip $Y=\SO(V)/J$ with the normal homogeneous
metric induced by $Q_0$. Let $g$ be its pullback to
$M=\Spin(V)/H$ under the covering $p_1$ of Section~\ref{sec:spin}.

Put $S_J=\rho(S)=\prod_i S_i$ and $\s_J=\Lie S_J$.
Since $\rho(H)=J$ and $V^{S_J}=V^S$, we have
\[
 t=\dim V^J,\qquad d=\dim U^{S_J},\qquad r=\rank J=\rank H .
\]

\Needspace{9\baselineskip}
\begin{proposition}\label{lengthprop}
Let $J\subset\SO(V)$ and $H=(\rho^{-1}(J))^0$ be as in
Section~\ref{sec:spin}. Assume that each $J_i$ acts only on its
corresponding module $V_i$ from Table~\ref{modules} and that
\eqref{ex:input} holds. For every $v\in\mathbb S(V)$ and either
lift $a\in\Spin(V)$ of $\sigma_v$, the left translations $L_{\sigma_v}$
on $Y$ and $L_a$ on $M$ have the same constant displacement
\begin{equation}\label{ex:length}
 \delta_{L_{\sigma_v}}=\delta_{L_a}
       =\pi\sqrt{\frac{n+t+d-1-r}{3}}\,.
\end{equation}
For $Q=cQ_0$ $(c>0)$ the displacement scales by $\sqrt c$,
hence by $\sqrt{2(N-2)}$ for $Q=-\kappa$.
\end{proposition}
\begin{proof}
\emph{Equality of the displacements.}
Scaling the metric by $c$ multiplies all lengths by $\sqrt c$,
so we work with $Q_0$.
Both $(\SO(V),J)$ and $(\Spin(V),H)$ satisfy \eqref{exception}.
By Proposition~\ref{suff}, $L_{\sigma_v}$ is CW on $Y$, and
$L_a$ and $L_{za}$ are CW on $M$. The latter two are conjugate.
Indeed, by Remark~\ref{orders}, $a=\pm u_1\cdots u_{2n}$ for
an orthonormal basis $u_1,\ldots,u_{2n}$ of $v^\perp$.
Conjugation by $b=vu_1\in\Spin(V)$ sends $u_1$ to $-u_1$
and fixes $u_2,\ldots,u_{2n}$. Thus $bab^{-1}=-a=za$,
so $L_bL_aL_b^{-1}=L_{za}$ and $\delta_{L_a}=\delta_{L_{za}}$.

For $x\in M$, the fibre over $L_{\sigma_v}p_1(x)$ is
$\{L_a x,L_{za}x\}$, a singleton if $z\in H$. The distance
from $p_1(x)$ to $L_{\sigma_v}p_1(x)$ equals the distance
from $x$ to this fibre, since $p_1$ is a Riemannian covering.
Hence
\[
 \delta_{L_{\sigma_v}}
 =\min\{d_g(x,L_a x),d_g(x,L_{za}x)\}
 =\delta_{L_a}.
\]

\smallskip\noindent
\emph{Reduction to a maximal torus of $J$.}
We compute the common value $\delta$ in \eqref{ex:length} on $Y$.
By \eqref{disp}, $\delta=\dist_{Q_0}(\Or_{\sigma_v},J)$.
Choose a closest pair
$(\sigma_w,j_0)\in\Or_{\sigma_v}\times J$. Conjugating the pair
by an element of $J$, we may assume that $j_0\in S_J$.
Lemma~\ref{closest} then shows that $S_J$ centralizes $\sigma_w$.
Thus $S_J$ preserves the line $\R w$ and, by connectedness,
fixes $w$. Since $j_0$ already realizes the minimum over $J$,
\[
 \delta^2=\min_{\xi\in\s_J}
          d_{Q_0}(I_V,\sigma_w\exp(-\xi))^2 .
\]

On $V^{S_J}\ominus\R w$ the product $\sigma_w\exp(-\xi)$
acts as $-I$, giving $(t+d-1)/2$ rotation angles equal to $\pi$.
On the real plane corresponding to a positive weight $\beta$
of $V_\C$, the rotation angle is $\pi-\beta(\xi)$ modulo $2\pi$.
Put $\tau(x)=\min_{k\in\Z}|x-2\pi k|$. With our normalization,
the squared distance from $I_V$ in $\SO(V)$ is the sum of
the squares of the principal rotation angles
\cite[Lemma~2.1]{YZ}. Indeed, a minimizing geodesic from $I_V$
has the form $s\mapsto\exp(sA)$, $0\le s\le1$. In orthogonal
rotation planes, $Q_0(A,A)$ is the sum of the squared angular
speeds. Reducing each speed modulo $2\pi$ to $[-\pi,\pi]$
preserves the endpoint, so a minimizing logarithm has all its
speeds in this interval. Hence
\[
 \delta^2=\frac{t+d-1}{2}\pi^2+
          \min_{\xi\in\s_J}\sum_{\beta>0}\tau(\pi-\beta(\xi))^2 .
\]

\smallskip\noindent
\emph{Minimization on the fundamental alcove.}
The nonzero $S_J$-weights of $V_\C$ form a reduced root system
of rank $r$, each weight occurring once. Indeed, by
Table~\ref{modules} each factor contributes all its roots or all
its short roots, and distinct factors act on separate summands.
The short roots of $B_s,C_s,F_4,G_2$ form systems of types
$A_1^s,D_s,D_4,A_2$, respectively, with $D_2=A_1^2$ and $D_3=A_3$.
The spans of the irreducible components form a direct sum equal
to $\s_J^*$, so the dual variables vary independently.
We may therefore minimize each component's contribution separately.

Fix a component of rank $s$ with $m$ positive roots and let
$A\subseteq\s_J^*$ be its span. In this calculation $\xi$ denotes
the corresponding variable in $A^*$. Let $\theta$ be the highest
root and $\varrho$ the half-sum of the positive roots of this
component. We identify $A$ with $A^*$ using the Weyl-invariant
inner product normalized by $(\theta,\theta)=2$. This auxiliary
inner product leaves the metric $Q_0$ unchanged. With this normalization, the
dual Coxeter number is $h^\vee=1+(\varrho,\theta)$ \cite[Example~1.2(2),~p.~1117]{Index}.

Since $x\mapsto\tau(\pi-x)^2$ is even, the sum over positive roots
is invariant under the Weyl group of this component. For $\eta$
in its coroot lattice, every root $\beta$ satisfies $\beta(\eta)\in\Z$.
The $2\pi$-periodicity of $\tau$ thus makes the sum invariant
under $\xi\mapsto\xi+2\pi\eta$. This argument uses only the
pairings with the roots of this component and requires no
identification with the cocharacter lattice of $J$.

These translations and the Weyl group generate the affine
Weyl group of the component, with periods scaled by $2\pi$. Since every orbit meets the closed fundamental alcove,
it suffices to minimize the sum on
\[
 \{\xi:\alpha(\xi)\ge0\text{ for all simple roots }\alpha,\ 
                           \theta(\xi)\le2\pi\}.
\]
On this alcove,
$0\le\beta(\xi)\le2\pi$ for every positive root $\beta$, and the
sum reduces to a quadratic polynomial,
\[
 \sum_{\beta>0}(\pi-\beta(\xi))^2
    =m\pi^2-4\pi(\varrho,\xi)+h^\vee |\xi|^2 .
\]
Here we used $\sum_{\beta>0}\beta(\xi)^2=h^\vee |\xi|^2$
\cite[Section~2, (2.3)]{Index}. The unconstrained minimizer
$\xi_*=2\pi\varrho/h^\vee$ is dominant and lies in the alcove
because $(\varrho,\theta)=h^\vee-1$. By the Freudenthal--de
Vries formula \cite[Section~2, (2.2)]{Index},
$|\varrho|^2=h^\vee(2m+s)/12$. Thus the minimum is
\[
    m\pi^2-\frac{4\pi^2}{h^\vee}|\varrho|^2
                =\frac{\pi^2}{3}(m-s).
\]
The ranks of the components sum to $r$, and the number of
positive weights is $(N-t-d)/2$, one for each rotation plane
in $(V^{S_J})^\perp$. Adding the contribution from $V^{S_J}$ and
taking the nonnegative square root gives
\[
 \delta=\pi\sqrt{\frac{t+d-1}{2}
         +\frac13\left(\frac{N-t-d}{2}-r\right)}
       =\pi\sqrt{\frac{n+t+d-1-r}{3}}\,.
 \qedhere
\]
\end{proof}

\subsection{The identity component criterion for oriented real flags}\label{flags}

We conclude with the CW involution of Yan and Zhang
\cite{YZ}. In this subsection we no longer
assume \eqref{exception}, and $N$ may be even. We use the
orthogonal presentation $M=G/J$, where
\[
 V=E\oplus W_1\oplus\cdots\oplus W_\ell,\qquad
 G=\SO(V),\qquad J=\prod_{j=1}^{\ell}\SO(W_j).
\]
Equip $M$ with the normal homogeneous metric $g$ induced by
$Q_0(A,B)=-\tfrac12\tr(AB)$ and put $I=\Isom(M,g)$.
Let $t=\dim E$, $k_j=\dim W_j\ge2$ and $N=\dim V\ge5$.
We assume that $\ell\ge1$ and that the number $q=t+\ell$ of
blocks is odd and at least three. An ordered orthonormal basis
of $E$ specifies the first $t$ oriented lines of the flag.
The other blocks have dimensions $k_1,\ldots,k_\ell$.

For unit vectors $v\in V$ and $e_j\in W_j$ put
\[
 r_v=I_V-2vv^t,\qquad
 w=(-I_E)\oplus\bigoplus_{j=1}^{\ell}(I_{W_j}-2e_je_j^t),
 \qquad \gamma(xJ)=r_vxwJ .
\]
Both $r_v$ and $w$ reverse orientation, and $w$ normalizes $J$.
Thus $\gamma$ is the composition of the isometry induced by
conjugation by $w$ with left translation by $r_vw\in G$.
Since $r_v^2=w^2=I_V$, we have $\gamma^2=\mathrm{id}_M$.
As $-\kappa=2(N-2)Q_0$, the displacement in
\cite[Theorem~1.1(i)]{YZ} becomes $\delta_\gamma=\pi\sqrt{(q-1)/2}$
in our normalization.
Thus $\langle\gamma\rangle=\{\mathrm{id}_M,\gamma\}$ is a CW subgroup.

The following criterion is implicit in \cite[proof of Proposition~3.4,
pp.~9--10]{YZ}. Indeed, $\gamma\in I^0$ if and only if
$\gamma\in C_I(\gamma)^0$, since every element of the compact connected
group $I^0$ lies in a torus. We give an alternative proof using
Theorem~\ref{main}.

\begin{proposition}\label{flagcriterion}
The involution $\gamma$ lies in $I^0$ if and only if every $k_j$ is odd.
\end{proposition}
\begin{proof}
Choose two orthonormal vectors in $W_1$ and pair them with
unit vectors from two other blocks, counting the oriented
lines separately. The resulting infinitesimal rotations are
horizontal and commute. They span a flat plane by
\eqref{normalcurv}, so $M$ is not locally round.

Conjugation by $\gamma$ acts on $\Lie L(G)\simeq\so(V)$ by
$X\mapsto r_vXr_v^{-1}$. This action is nontrivial, so $\gamma$
does not centralize $L(G)$. Suppose $\gamma\in I^0$. By
Theorem~\ref{main}\textup{(ii)} and \textup{(iii)}, the CW subgroup
$\langle\gamma\rangle$ lies in $L(G)$. Write $\gamma=L_a$ with
$a\in G$. Then $a^{-1}r_v$ commutes with $\so(V)$, so
$a^{-1}r_v=\varepsilon I_V$ for $\varepsilon=\pm1$.
Evaluating $\gamma=L_a$ at $eJ$ gives
$\varepsilon w\in J$. On each block $W_j$ we obtain
\[
       1=\det\big((\varepsilon w)|_{W_j}\big)
         =-\varepsilon^{k_j},
\]
which forces every $k_j$ to be odd.

Conversely, if every $k_j$ is odd, then $N$ is odd since
$N\equiv q\pmod2$. Now $-w$ fixes $E$ pointwise and has
determinant one on each $W_j$. Thus $-w\in J$ and
$\gamma=L_{-r_v}=L_{\sigma_v}\in I^0$.
\end{proof}

When all $k_j$ are odd, the standard $\SO(W_j)$-module is adjoint if
$k_j=3$ and little adjoint if $k_j\ge5$. Each block contributes
one fixed direction for a maximal torus, so $d=\ell$ and $t+d=q$.
Thus \eqref{exception} holds. Substituting
$r=\sum_j(k_j-1)/2=(N-q)/2$ in \eqref{ex:length} recovers
$\delta_\gamma=\pi\sqrt{(q-1)/2}$.

\section*{Declarations}
\noindent\textbf{Acknowledgments.}\par\nobreak
\noindent Zaili Yan is supported by the Zhejiang Provincial Natural
Science Foundation of China (Grant No.~LMS25A010010).

\smallskip\noindent Hui Zhang is supported by the National Natural
Science Foundation of China (Grant No.~12301032), the Natural
Science Foundation of Jiangsu Province (Grant No.~BK20230803)
and the Zhishan Scholars Programs of Southeast University
(Grant No.~2242024RCB0039).

\smallskip\noindent Shaoxiang Zhang is partially supported by the
Natural Science Foundation of Shandong Province
(Grant No.~ZR2026MS0024) and the Science and Technology Support
Plan for Youth Innovation of Colleges and Universities of
Shandong Province of China (Grant No.~2023KJ090).

\medskip\noindent\textbf{AI Disclosure.}
The authors used ChatGPT to assist in developing and checking
arguments and examples, organizing the manuscript and editing
the English text. The authors verified the mathematical statements,
proofs, computations, references and conclusions and take full
responsibility for the content of this manuscript.

\medskip\noindent\textbf{Data availability statement.}
This manuscript has no associated data.

\medskip\noindent\textbf{Conflicts of interest.}
The authors declare that they have no conflict of interest.

\end{document}